\documentclass[11pt]{article}

\usepackage[T1]{fontenc}
\usepackage[utf8]{inputenc}
\usepackage{lmodern,microtype}
\usepackage[a4paper,margin=28mm]{geometry}
\usepackage{amsmath,amssymb,amsthm,mathtools,mathrsfs,needspace,array}
\usepackage{aliascnt,xcolor}
\usepackage{hyperref}
\usepackage[nameinlink,capitalise,noabbrev]{cleveref}
\usepackage{fancyhdr}
\definecolor{inklink}{RGB}{31,72,100}
\hypersetup{colorlinks=true,linkcolor=inklink,citecolor=inklink,
  urlcolor=inklink,pdftitle={The Oka Locus, the Kobayashi-Eisenman Pseudovolume and Holomorphic Dominability},
  pdfauthor={Jingcao Wu and Chunhuizi Zhou},
  pdfsubject={Deformations of blowups of abelian varieties, intermediate hyperbolicity and holomorphic dominability},
  pdfkeywords={Deformations of Oka manifolds, blowups of abelian varieties, Kobayashi-Eisenman pseudovolume, intermediate hyperbolicity, holomorphic dominability, conjugate varieties}}
\newtheorem{theorem}{Theorem}[section]
\newaliascnt{proposition}{theorem}
\newtheorem{proposition}[proposition]{Proposition}
\aliascntresetthe{proposition}
\newaliascnt{lemma}{theorem}
\newtheorem{lemma}[lemma]{Lemma}
\aliascntresetthe{lemma}
\newaliascnt{corollary}{theorem}
\newtheorem{corollary}[corollary]{Corollary}
\aliascntresetthe{corollary}
\newenvironment{resultparts}
  {\begin{enumerate}

   \setlength{\itemsep}{.2em}\setlength{\parsep}{0pt}}
  {\end{enumerate}}
\crefformat{enumi}{#2(#1)#3}
\newcommand{\C}{\mathbb C}
\newcommand{\R}{\mathbb R}
\newcommand{\Q}{\mathbb Q}
\newcommand{\HH}{\mathfrak H}
\newcommand{\Ag}{\mathcal A}
\newcommand{\Aff}{\mathbb A}
\newcommand{\cont}{\mathfrak c}
\DeclareMathOperator{\Dom}{Dom}
\DeclareMathOperator{\ess}{ess}
\DeclareMathOperator{\Hilb}{Hilb}
\DeclareMathOperator{\Aut}{Aut}
\newcommand{\Z}{\mathbb Z}
\newcommand{\PP}{\mathbb P}
\newcommand{\OO}{\mathcal O}
\newcommand{\dd}{\mathrm d}
\newcommand{\ii}{\mathrm i}
\DeclareMathOperator{\Bl}{Bl}

\DeclareMathOperator{\rk}{rank}
\DeclareMathOperator{\dist}{dist}
\DeclareMathOperator{\Sym}{Sym}
\DeclareMathOperator{\id}{id}
\numberwithin{equation}{section}

\newcommand{\B}{\mathbb B}
\newcommand{\N}{\mathcal N}
\newcommand{\eps}{\varepsilon}
\newcommand{\one}{\mathbf 1}
\DeclareMathOperator{\pr}{pr}
\DeclareMathOperator{\vol}{vol}
\DeclareMathOperator{\Span}{span}
\DeclareMathOperator{\Gr}{Gr}
\DeclareMathOperator{\Sp}{Sp}
\newcommand{\A}{\mathbb A}
\newcommand{\NN}{\mathbb N}
\newcommand{\VV}{\mathcal V}
\newcommand{\FF}{\mathbf L}
\newcommand{\RR}{\mathsf{Real}}
\newcommand{\Dloc}{\mathcal D}
\newcommand{\GG}{\mathbb G}
\newcommand{\Fit}{\operatorname{Fit}}
\DeclareMathOperator{\Hol}{Hol}
\newcommand{\defeqv}{\ \Longleftrightarrow\ }
\newcommand{\smallhead}[1]{\par\medskip\noindent\textit{#1.}\enspace}
\makeatletter
\renewcommand{\@maketitle}{%
  \begingroup
    \centering
    \vspace*{-3.6em}
    {\LARGE\@title\par}
    \ifx\@author\@empty\else\medskip
      {\large\begin{tabular}[t]{c}\@author\end{tabular}\par}\fi
    \ifx\@date\@empty\else\smallskip{\@date\par}\fi
  \endgroup
  \vspace{-.45em}}
\makeatother
\title{\bfseries The Oka Locus, the Kobayashi--Eisenman\\Pseudovolume and Holomorphic Dominability}
\author{Jingcao Wu\thanks{School of Mathematics, Shanghai University of Finance and Economics, Shanghai 200433, People's Republic of China. E-mail: \texttt{wujincao@shufe.edu.cn} (J. Wu); \texttt{2025213183@stu.sufe.edu.cn} (C. Zhou).}
\and
Chunhuizi Zhou\footnotemark[1]}
\date{}

\begin{document}
\maketitle
\enlargethispage{.65\baselineskip}

\begingroup
\setlength{\leftmargini}{1em}
\begin{abstract}
For every $n\ge1000$ we construct a smooth projective family of blowups of abelian $n$-folds whose Oka locus is a dense $G_\delta$ of Lebesgue measure zero. Every fiber is special and Oka-1, yet almost every fiber fails the basic Oka property.

The fibers have Kodaira dimension zero and vanishing Kobayashi--Royden pseudometric. On almost every fiber, however, the Eisenman $p$-pseudometrics are generically positive for $402\le p\le n$. This disproves Kobayashi's volume conjecture and Campana's vanishing prediction for special varieties.

Moving the centers on a fixed abelian variety can change holomorphic dominability. We deduce that only the identity and complex conjugation preserve dominability on all smooth projective $n$-folds.
\end{abstract}
\endgroup

{\small
\noindent\textit{2020 Mathematics Subject Classification.}
Primary 32Q56. Secondary 32F45, 32H02, 32G05, 14K20.

\noindent\textit{Keywords.} Deformations of Oka manifolds, blowups of abelian varieties, Kobayashi--Eisenman pseudovolume, intermediate hyperbolicity, holomorphic dominability.\par}

\section{Introduction}

\subsection{Two families of blowups}

Does the Oka property persist under small deformations? Forstneri\v c and L\'arusson asked this question after showing that the Oka locus need not be closed in a family of compact complex manifolds \cite[after Corollary~5]{FLflex}. L\'arusson proved that it is always a $G_\delta$ \cite[Corollary~8]{Larusson}. We show that it can be dense and have measure zero even in a smooth projective family.

Write $\B^p\subset\C^p$ for the unit ball and $\Delta=\B^1$. We use translation-invariant Hermitian metrics on abelian varieties.

\begin{theorem}[Varying the periods]\label{thm:periodfamily}
For every $n\ge1000$ there is a smooth projective family $\mathscr Y\to B$ with connected fibers over a ball $B$ centered at $\tau_0=\ii I_n$ in Siegel space $\HH_n$. Each projection
\[
    \rho_\tau\colon Y_\tau\longrightarrow A_\tau=\C^n/(\Z^n+\tau\Z^n)
\]
is a composition of blowups along smooth centers of codimension two.
\begin{resultparts}
\item The Oka locus $\{\tau\in B:Y_\tau\text{ is Oka}\}$ contains $\tau_0$ and is a dense $G_\delta$ of Lebesgue measure zero.
\item Every $Y_\tau$ is special in Campana's sense and Oka-1, with $\kappa(Y_\tau)=0$.
\item\label{itm:period-rank} For each $\tau$ in a full-measure set $B'\subset B$, some continuous map $(\C^*)^n\to Y_\tau$ is not homotopic to any holomorphic map. Write $\pi\colon X\to A$ for $\rho_\tau$. There is a constant $C=C_\tau>0$ such that
\begin{equation}\label{eq:ball}
  \big\|{\textstyle\bigwedge^p}\dd(\pi\circ h)_0\big\|\le C
  \qquad(402\le p\le n,\quad h\colon\B^p\to X\ \text{holomorphic}).
\end{equation}
\end{resultparts}
\end{theorem}

Thus the Oka locus is neither open nor closed. This disproves the conjecture of An, Du, Guo, Wang and Xie that the Oka property is constant in smooth projective families with connected base and fibers \cite[Conjecture~10.3]{ADGWX}.

A manifold satisfies the \emph{basic Oka property} (BOP), or Gromov's $h$-principle, if every continuous map to it from a Stein manifold is homotopic to a holomorphic map \cite[Definition~1.1]{CW}. Every Oka manifold satisfies BOP. Yet arbitrarily small deformations of $Y_{\tau_0}$ fail BOP. In fact, for almost every complex line $L$ through $\tau_0$, almost every fiber over $B\cap L$ fails BOP.

Elliptic subgroups give Oka fibers at a dense set of periods \cite[Theorem~1.11]{ADGWX}. The key to the measure statement is to choose the translations once so that \eqref{eq:ball} holds at almost every period.

A complex $n$-fold $X$ is \emph{dominable} if some holomorphic map $\C^n\to X$ has rank $n$ somewhere. Dilation rules this out whenever \eqref{eq:ball} holds for $p=n$. Our second family shows that moving the centers alone can change dominability.

Smooth centers are \emph{simultaneously transverse} if, at each point, the ambient tangent space surjects onto the direct sum of the normal spaces of the centers through that point.

\begin{theorem}[Moving the centers]\label{thm:main}
For every $n\ge1000$ there exist a principally polarized abelian $n$-fold $A$, a smooth irreducible quasi-projective curve $T$, a projective morphism $\Pi\colon\mathcal X\to A\times T$ and nonempty Euclidean open sets $V_\pm\subset T(\C)$ with the following properties.
\begin{resultparts}
\item The family $\mathcal X\to T$ is smooth and projective with connected fibers. Each $\pi_t\colon X_t\to A$ is the fiber product over $A$ of blowups along finitely many smooth, simultaneously transverse centers of codimension two with union $Z_t$. Each $X_t$ is special, Oka-1 and $\C$-connected, with $\kappa(X_t)=0$.
\item\label{itm:main-rank} For $t\in V_-$ the projections $\pi_t$ satisfy \eqref{eq:ball} with a common constant $C$. Every holomorphic map $\Delta^{n-1}\times\C\to X_t$ has rank $<n$ everywhere. For each such $t$, some continuous map $(\C^*)^n\to X_t$ is not homotopic to any holomorphic map. Thus $X_t$ fails BOP.
\item A single holomorphic map $G\colon\C^n\to A$ of rank $n$ at zero misses $Z_t$ for all $t\in V_+$. In normalized period coordinates $A=\C^n/(\Z^n+\tau\Z^n)$, the real torus $\R^n/\Z^n$ also misses $Z_t$ for every $t\in V_+$.
\end{resultparts}
\end{theorem}

Thus $G$ lifts to dominate every fiber over $V_+$. Whether these fibers are Oka remains open. No fiber over $V_-$ is dominable.

\subsection{Pseudovolume and intermediate hyperbolicity}

Let $\pi\colon X\to A$ be a fiber projection satisfying \eqref{eq:ball} in either family. Put $E=\operatorname{Exc}(\pi)$ and $U=X\setminus E$. With the unit ball normalization, \eqref{eq:ball} gives
\begin{equation}\label{eq:eisenman-lower}
 e_{p,X}(x,\xi)\ \ge\ C^{-1}\big\|(\textstyle\bigwedge^p\dd\pi_x)\xi\big\|
 \qquad(402\le p\le n)
\end{equation}
for decomposable $\xi\in\bigwedge^p T_xX$. The right side is continuous and positive for $\xi\ne0$ over $U$.

Write $k_X$ for the Kobayashi--Royden pseudometric, $\Psi_X$ for the Kobayashi--Eisenman pseudovolume and $\widetilde\Psi_X$ for Yau's meromorphic pseudovolume. For a smooth projective variety $Y$, let $c_Y\colon Y\dashrightarrow C(Y)$ be Campana's core and put $\ess(Y)=\dim C(Y)$.

\Needspace{11\baselineskip}
\begin{theorem}[Pseudovolume and intermediate hyperbolicity]\label{thm:volume}
Let $\pi\colon X\to A$ be $\rho_\tau$ for $\tau\in B'$ in \cref{thm:periodfamily}\cref{itm:period-rank} or $\pi_t$ for $t\in V_-$ in \cref{thm:main}\cref{itm:main-rank}.
\begin{resultparts}
\item\label{itm:volume} We have $k_X\equiv0$. For $x\in U$ and $0\ne\xi\in\bigwedge^n T_xX$,
\begin{equation}\label{eq:vol}
 \Psi_{X,x}(\xi)\ \ge\ C^{-1}\big\|(\textstyle\bigwedge^n\dd\pi_x)\xi\big\|>0,
 \qquad \widetilde\Psi_{X,x}(\xi)=0 .
\end{equation}
The variety $X$ is measure hyperbolic and fails to be algebraically measure hyperbolic in the sense of \cite[Definitions~1.9 and~2.20]{Voisin}.
\item\label{itm:core} We have $\ess(X)=0$, yet $e_{p,X}\not\equiv0$ for $402\le p\le n$. Let $S$ be a smooth projective variety of general type with $402\le\dim S<n$. The core of $Y=X\times S$ is the projection to $S$. At every point of $U\times S$, $e_{p,Y}$ is positive on all nonzero decomposable vertical $p$-vectors for $402\le p\le n$.
\item\label{itm:etesse} For $402\le p\le n$, $X$ satisfies only condition~\textup{(3)} of the ten in \cite[Conjecture~5]{Etesse}. It is pseudo $p$-analytically hyperbolic with exceptional set $E$.
\end{resultparts}
\end{theorem}

Griffiths, Kobayashi and Ochiai proved that $\Psi_X$ is generically positive on smooth projective varieties of general type \cite[Theorem~1.29]{Voisin}. Part~\cref{itm:volume} gives the same positivity with $\kappa(X)=0$ and $k_X\equiv0$. This disproves both Kobayashi's volume conjecture \cite[Conjecture~1.39]{Voisin} and the prediction that everywhere degenerate $k_X$ forces $\Psi_X$ to vanish almost everywhere \cite[Conjecture~1.24]{Voisin}.

These examples also disprove the implication from measure hyperbolicity to general type in Demailly's conjecture \cite[Conjecture~4.6]{Demailly}, restated by Iwai \cite[Conjecture~7.5]{Iwai}. They answer Voisin's first question after \cite[Conjecture~2.21, p.~92]{Voisin} negatively and agree with that conjecture and the predicted vanishing of $\widetilde\Psi_X$ \cite[Conjecture~1.41]{Voisin}. On $X$, Voisin's comparison conjecture for analytic $K$-correspondences and Dedieu's vanishing conjecture are incompatible (\cref{sec:volume}).

Campana \cite[Remark~9.17, p.~618]{Campana} predicted that the Eisenman length function vanishes identically exactly when $p>\ess(Y)$ and comes from the orbifold base of the core when $p\le\ess(Y)$. We interpret the length function as the holomorphic Eisenman pseudometric on decomposable $p$-vectors. Part~\cref{itm:core} contradicts both predictions on one product. Take $S$ to be a product of $403$ curves of genus at least two. Then $e_{402,Y}$ cannot come from $S$, and $e_{404,Y}$ does not vanish identically. The Kobayashi pseudodistance on $Y$ is the pullback of that on $S$, as predicted in \cite[Conjecture~9.16]{Campana}.

Etesse \cite[Conjecture~5]{Etesse} proposed that general type and several forms of analytic, Picard and algebraic hyperbolicity are equivalent. Part~\cref{itm:etesse} separates pseudo $p$-analytic hyperbolicity from all nine other conditions on a single fiber for every $402\le p\le n$.

\subsection{The \texorpdfstring{$h$}{h}-principle and blowups}

Does specialness or $\C$-connectedness imply BOP \cite[Question~1.8]{CW}? Is every special projective manifold Oka \cite[Problem~11.3]{Fsurvey}? The fibers over $V_-$ in \cref{thm:main} answer both questions negatively. To see why BOP fails, transport a lift of the real torus from a fiber over $V_+$ to one over $V_-$. The pullback of the invariant volume form on $A$ still has period one on the real torus. A holomorphic representative would therefore have full rank somewhere, contrary to \eqref{eq:ball} after dilation on the universal cover.

The Oka-1 property concerns approximation and jet interpolation for maps from open Riemann surfaces \cite[Definition~1.1]{AF}. All our fibers are Oka-1 by bimeromorphic invariance \cite[Corollary~3.2]{FL}, in agreement with \cite[Conjecture~10.1]{ADGWX}. Thus a compact Oka-1 manifold can fail to be Oka \cite[Problem~2.11(c)]{AF}, even in the projective case of \cite[Conjecture~10.2]{ADGWX}. Whether BOP implies the Oka property for projective manifolds remains open \cite[Question~9.1]{CW}.

Gromov \cite[\S3.4(F)]{Gromov} proposed that every smooth projective variety admitting no dominant rational map to a positive-dimensional variety of general type should be $\mathrm{Ell}_\infty$ (Oka). See also \cite[\S4.1]{Zaidenberg}. Weakly special varieties with nonzero Kobayashi pseudodistance already contradict this prediction \cite[Remark~2.2(10)]{CW}. Our examples show that even specialness in Campana's sense does not imply the Oka property \cite[\S1]{GHX}.

Starting from $A$, follow the blowups leading to a fiber over $V_-$. The first failures of the Oka property and of BOP give the following examples.

\Needspace{10\baselineskip}

\begin{corollary}[Failure of the Oka property and BOP under blowups]\label{cor:oka}
Let $n\ge1000$.
\begin{resultparts}
\item\label{itm:blow} There exist a smooth projective Oka $n$-fold $M$ and a smooth connected closed algebraic subvariety $D\subset M$ of codimension two such that neither $\Bl_D M$ nor $M\setminus D$ is Oka. Moreover, $M\setminus D$ is Oka-1.
\item\label{itm:bop-blow} There exist a smooth projective $n$-fold $M$ satisfying BOP and a smooth connected closed algebraic subvariety $D\subset M$ of codimension two such that $\Bl_D M$ fails BOP.
\end{resultparts}
\end{corollary}

Part~\cref{itm:blow} answers Forstneri\v c's blowup question \cite[Problem~6.23]{Fsurvey}. It also settles the birational invariance questions of Forstneri\v c \cite[Problem~6.4]{Fflex} and L\'arusson and Truong \cite[p.~152]{LT} negatively for smooth projective varieties. Part~\cref{itm:bop-blow} answers the analogous question of Campana and Winkelmann for BOP \cite[\S9, (i), p.~312]{CW}. The two failures may occur at different steps. In each case $M$ lacks the stronger algebraic convex approximation property (aCAP), which these blowups preserve \cite[Theorem~6.18]{Fsurvey}.

A projective manifold is Oka exactly when it admits a dominating holomorphic spray \cite[Theorem~1.1]{FLell}. On a nonprojective torus, blowing up a point can destroy analytic ellipticity while preserving the Oka property \cite{KM}. In part~\cref{itm:blow} the blowup destroys both. This answers Zaidenberg's question \cite[\S4.2]{Zaidenberg} for analytic ellipticity. The algebraic case remains open here.

For $\C^m$, Du \cite[Theorem~1.6]{Du} constructed nondominable blowups along a properly embedded $\C$ for $m\ge3$, and Kusakabe \cite[Example~A.3]{Kusakabe} along discrete centers for $m\ge2$. Du's curve $S\subset\C^3$ also answers Forstneri\v c's complement problem \cite[\S2.3.3, p.~761]{Fback} in codimension two. Its complement is Oka-1 \cite[Corollary~2.9]{AF}. If it were Oka, so would be the blowup \cite[Theorem~1.12]{ADGWX}. Part~\cref{itm:blow} gives a smooth projective example. Neither example treats the removal of a point.

\subsection{Dominability and the real subfield}

Which smooth connected complex projective $n$-folds are dominable \cite[\S2.4]{Cascini}? Kobayashi and Ochiai \cite{KO} exclude varieties of general type. Campana \cite[Definition~8.10 and Corollary~8.11]{Campana} shows that dominability implies specialness. The fibers over $V_-$ rule out the converse.

For surfaces of Kodaira dimension less than two, Buzzard and Lu \cite{BL} related dominability to the existence of a Zariski-dense entire curve, leaving aside surfaces birational to a K3 surface that is neither elliptic nor Kummer. Lu \cite[\S\S1, 6]{Lu} asked whether these two properties and vanishing of the Kobayashi pseudodistance are equivalent in general.

Both families give counterexamples. Every fiber $X$ satisfying \eqref{eq:ball} has a dense entire curve and vanishing Kobayashi pseudodistance. Yet any holomorphic map $\C^m\to X$ whose image meets the complement of the exceptional locus has rank at most $401$ everywhere (\cref{sec:family}). Any two points of $X$ lie on one entire curve, but no holomorphic map from $\C^m$ covers a nonempty open set. Thus $X$ is $\C$-connected and fails to be densely sub-Euclidean. This rules out the converse of \textup{(C)} $\Rightarrow$ \textup{(B)} in Gromov \cite[\S3.4(B)--(D)]{Gromov} even for smooth projective varieties. Kaliman \cite{Kaliman} gave a Stein example.

Let $\mathscr X_n$ be the class of smooth connected complex projective $n$-folds and let $\Dom(X)\in\{0,1\}$ indicate whether $X$ is dominable. Write $X^\sigma$ for the conjugate of $X$ under $\sigma\in\Aut(\C)$, $\kappa_{\C}$ for complex conjugation and $\cont=|\C|$.

\Needspace{12\baselineskip}
\begin{theorem}[Conjugation and holomorphic dominability]\label{thm:symmetry}
Let $\mathcal X\to T$ be the family of \cref{thm:main} in dimension $n\ge1000$.
\begin{resultparts}
\item\label{itm:conjugates} For every subfield $k\subseteq\C$ and every subset $E\subset T(\C)$ with $|k|,|E|<\cont$, there exist $t_\pm\in V_\pm\setminus E$ and $\sigma\in\Aut(\C/k)$ such that
\[
 X_{t_+}^\sigma\simeq_\C X_{t_-},\qquad
 \Dom(X_{t_+})=1,\qquad \Dom(X_{t_-})=0 .
\]
We may take $\sigma$ to fix a field of definition of the family and of $A$.
\item\label{itm:symmetry} The group of field automorphisms preserving dominability is
\[
 \big\{\sigma\in\Aut(\C):\Dom(Y^\sigma)=\Dom(Y)\ \text{for all }Y\in\mathscr X_n\big\}
   =\{\id,\kappa_{\C}\}.
\]
For each $\sigma$ outside this group there exists $t\in T(\C)$ with $\Dom(X_t^\sigma)\ne\Dom(X_t)$.
\end{resultparts}
\end{theorem}

In part~\cref{itm:conjugates} the two fibers are birational over $\C$, diffeomorphic and isomorphic as $k$-schemes. In part~\cref{itm:symmetry} we prescribe $\sigma$, so the conjugate may lie in a different family.

\smallhead{Intrinsic classification}
Call a criterion $\Phi$ \emph{invariant under transport over $k$} if $\Phi(Y^\sigma)=\Phi(Y)$ for all $Y$ and $\sigma\in\Aut(\C/k)$. This includes criteria expressed by algebraic relations over $k$ among varieties, morphisms, cycles and line bundles. By \cref{thm:symmetry}\cref{itm:symmetry}, no such criterion characterizes dominability on $\mathscr X_n$ if $n\ge1000$ and $\R\not\subseteq k$. This applies even to proper algebraically closed subfields of cardinality $\cont$.

Let $\VV$ be a small skeleton of the category of reduced separated schemes of finite type over $\C$ with all regular maps. Call a criterion \emph{intrinsic} if every autoequivalence of $\VV$ preserves it. Since scalar transport is an autoequivalence, \cref{thm:symmetry}\cref{itm:conjugates} rules out an intrinsic solution to Cascini's problem for $n\ge1000$. The unrestricted classification remains open.

\smallhead{Uniform definability}
The first-order language of $\VV$ has objects, arrows, source, target, identities and composition. An expansion $\mathcal M$ may add sorts, relations, functions and parameters. We fix the parameters throughout.

By \cref{lem:field} the affine line is characterized as a ring object up to unique ring isomorphism. For each copy $\mathbf K=(K,+,\cdot,0,1)$, write $\RR(\mathbf K,x)$ if this isomorphism sends $x$ to a real number.

\Needspace{8\baselineskip}
\begin{theorem}[Uniform definability]\label{thm:classification}
For any expansion $\mathcal M$ of $\VV$ the following are equivalent.
\begin{resultparts}
\item\label{itm:real} $\RR$ is definable in $\mathcal M$.
\item\label{itm:all-dim} A single first-order formula of $\mathcal M$ in an object variable defines dominability on $\bigcup_{n\ge0}\mathscr X_n$.
\item\label{itm:fixed-dim} For some fixed $n\ge1000$ a first-order formula of $\mathcal M$ defines dominability on $\mathscr X_n$.
\end{resultparts}
In \cref{itm:fixed-dim} it suffices to test the fibers of one Hilbert family as in \cref{cor:hilbert}. In both cases the formula may take arbitrary values outside the prescribed class.
\end{theorem}

Even with finitely many parameters, the pure category admits no such formula. The implication \cref{itm:real} $\Rightarrow$ \cref{itm:all-dim} uses real numbers to encode sequences of polynomial maps and gives no effective classification. For the Hilbert family above, \cref{cor:hilbert} gives sharp bounds on the number of constructible tests and polynomial equations needed to describe the dominable locus.

\medskip
Both constructions rest on a simple observation. A holomorphic ball meeting a smooth center of codimension two transversely cannot lift to the blowup. Winkelmann \cite[Theorem~1]{Winkelmann} used a blowup of an abelian threefold to confine nonconstant Brody curves to the exceptional divisor. We place the centers so that every sufficiently long affine complex disc passes close to one at a controlled angle (\cref{sec:incidence}). Rescaling then turns a large $p$-dimensional Jacobian, $p\ge402$, into a transverse intersection (\cref{sec:jacobian}).

In \cref{sec:construction} we move the centers away from a dominating map constructed using a Fatou--Bieberbach domain of Buzzard \cite[Remark~2.7]{Buzzard}. Transporting a lift of the real torus between the two configurations gives the obstruction to BOP. In \cref{sec:deform} one choice of translations works for almost every period. We then derive the pseudovolume bounds in \cref{sec:volume} and recover $\R$ from the dominable locus in \cref{sec:family}. Finally, \cref{sec:conjugate} gives conjugate varieties in distinct birational classes.

\section{A uniform incidence estimate for moving centers}
\label{sec:incidence}

We need two positions of the same centers. In one, every long affine complex disc passes close to a center at a controlled angle (\cref{prop:hit}). In the other, all centers miss a prescribed compact set. For the second position and for \cref{thm:periodfamily} we work near the product period.

In \cref{sec:incidence,sec:jacobian} fix $n\ge1000$, $N=2n$ and $V=\C^n$ with its standard Hermitian norm. Write $q\colon V\to A=V/\Lambda$ for the quotient by a lattice $\Lambda$. Give $A$ the induced flat metric and identify its tangent spaces with $V$ by translation.

For a closed algebraic subvariety $D\subset A$ of codimension two, a \emph{patch} is a compact subset of $D$ contained in a coordinate neighborhood where $D$ is smooth. Put $\N_y=(T_yD)^\perp$. Write $\pr_E$ for orthogonal projection onto $E$ and $s_{\min}$ for
the least singular value. Constants in $\lesssim$ may depend on the dimension and the fixed geometric data.

\subsection{A lattice estimate}
\label{lattice}
On $V=\R^N$ let $J$ be the complex structure and $\omega(x,y)=\langle Jx,y\rangle_{\R}$. Take $\Lambda=g\Z^N$ with $g\in\Sp(N,\R)$ preserving $\omega$. Since $\omega$ is integral
and unimodular on $\Lambda$, the Riemann relations give $A$ a principal polarization \cite[Ch.~4]{BirkenhakeLange}. Under the real Euclidean pairing the character lattice is $\Lambda^*=g^{-T}\Z^N$. We use real dimensions and Euclidean covolumes in the count below.

\begin{lemma}\label{lem:generic}
For Haar-almost every $g\in\Sp(N,\R)$ there is a constant $c_1=c_1(g)>0$ with the following property. If $U$ has real dimension $1\le r\le6$ and is spanned by $r$ integer vectors of lengths at most $H$, $H\ge1$, then
\begin{equation}\label{eq:dioph}
    \min_{x\in gU,\ |x|=1}\dist(Jx,gU)\ge c_1 H^{-10}.
\end{equation}
\end{lemma}
\begin{proof}
It suffices to work with a smooth compactly supported probability density on the symplectic group, since countably many such densities have positivity sets covering the group.

For every unit $u\in\R^N$, the vector $g^{-1}Jgu$ has a density bounded uniformly in $u$. Indeed, differentiating along $\exp(tB)g$ gives $g^{-1}[J,B]gu$. For $gu=e_1$, consider the matrices
\[
 B=\begin{pmatrix} S&T\\T&-S\end{pmatrix},                    \qquad S=S^T,\quad T=T^T.
\]
These matrices lie in the symplectic Lie algebra, anticommute with $J$ and have arbitrary first column. Thus $[J,B]=2JB$ gives surjectivity. Unitary conjugation and scaling cover all $gu\ne0$. Hence $(g,u)\mapsto(g^{-1}Jgu,u)$ is a submersion. A partition of unity in finitely many submersion charts over the compact support times the unit sphere gives the uniform density bound.

For fixed $U$ and unit $u\in U$, the probability that $g^{-1}Jgu$ lies within $t$ of $U$ is $O(t^{N-r})$ by boundedness of the range. If a unit $x\in gU$ satisfies $\dist(Jx,gU)\le t$, then $u=g^{-1}x/|g^{-1}x|$ satisfies $\dist(g^{-1}Jgu,U)\le Ct$. The same holds, with a larger constant, at the nearest point of a $t$-net on the unit sphere of $U$, since $g,g^{-1}$ are uniformly bounded. A net of size $O(t^{-r})$ gives probability $O(t^{N-2r})$.

There are $O(H^{Nr})$ tuples of generators. For $t=H^{-10}$ the union bound is summable over dyadic $H$, since $Nr-10(N-2r)\le-4N+120<0$. Borel--Cantelli gives \eqref{eq:dioph}
with $c_1=1$ at all sufficiently large dyadic scales, almost surely. This also excludes exact incidence at any scale. A finite minimum handles small scales, and rounding $H$ up costs at most $2^{10}$.
\end{proof}

Assume \eqref{eq:dioph} for the rest of \cref{lattice}. It excludes elliptic subvarieties of $A$, since their tangent lines are spanned over $\R$ by two lattice vectors. Thus $A$ has no elliptic factor even up to isogeny.

Suppose $W$ is spanned by $k$ independent dual lattice vectors, $N-6\le k\le N$, and let $h$ be the covolume of $\Lambda^*\cap W$ in $W$. For every complex line $\ell$ we have
\begin{equation}\label{eq:slab}
                     \|\pr_\ell|_W\|\gtrsim (1+h)^{-10}.
\end{equation}
For $k=N$ the claim is immediate. Otherwise write $W=g^{-T}W_0$. Form an integer matrix with rows a lattice basis of $W_0\cap\Z^N$. The exterior power norm bounds its maximal minors by $Ch$, since the change of coordinates is fixed. In particular $h$ is bounded below. Choose an invertible block of $k$ columns. Set one free coordinate at a time equal to its determinant and the others to zero. Cramer's rule gives $N-k$ integer vectors of length at most $Ch$ spanning the kernel $U=W_0^\perp$ over $\R$.

Now $W^\perp=gU$. If $\eta=\|\pr_\ell|_W\|=\|\pr_W|_\ell\|<1/2$, both a unit vector $v\in\ell$ and $Jv$ lie within $\eta$ of $gU$. Normalizing the projection of $v$ onto $gU$ gives a unit vector $x$ with $\dist(Jx,gU)\le3\eta$. Apply \eqref{eq:dioph} to obtain \eqref{eq:slab}.

\begin{lemma}\label{lem:count}
For a complex line $\ell\subset V$ put
\[
 \mathcal R_\ell(L,Q)=\{m\in\Lambda^*: |m|\le L,\ |\pr_\ell m|\le Q^{-155}\}.
\]
For $1\le L\le Q^2$ and $Q$ sufficiently large, uniformly in $\ell$,
\begin{equation}\label{eq:resonances}
\#\mathcal R_\ell(L,Q)\lesssim L^{N-7},\qquad\dim_\R\Span_\R\mathcal R_\ell(Q^{1/N},Q)\le N-4.
\end{equation}
\end{lemma}
\begin{proof}
Let $W$ be the real span of $\mathcal R_\ell(L,Q)$ and put $k=\dim_\R W$. For $k\le N-7$, packing in $W$ gives the first bound. Otherwise let $E$ be the region in $W$ cut out by the two inequalities and take $h$ as in \eqref{eq:slab}. We claim that
\begin{equation}\label{eq:count}
                 \#(E\cap\Lambda^*)\le (k+1)^k\vol_k(E)/h.
\end{equation}
Indeed, choose $k$ independent lattice vectors in $E$. Their half-open fundamental parallelepiped lies in $kE$, by convexity. If the generated sublattice has index $I$ in $\Lambda^*\cap W$, the parallelepiped has volume $Ih$. Within a single coset its translates by points of $E$ are disjoint and lie in $(k+1)E$. Thus each coset contributes at most $(k+1)^k\vol_k(E)/(Ih)$ points. Summing over the $I$ cosets gives \eqref{eq:count}.

The volume is $O(L^k)$. If $h\ge L^7$, \eqref{eq:count} suffices. Otherwise \eqref{eq:slab} bounds the largest singular value of $\pr_\ell|_W$ below by a constant times $L^{-70}$. Thus in at least one real coordinate of $W$ the slab cuts the width to $O(Q^{-155}L^{70})$. Hence
\[
 \vol_k(E)\lesssim L^{k-1+70}Q^{-155}\lesssim L^{N-7},
\]
since $L^{76}\le Q^{152}$. This proves the count.

For the dimension bound take $L=Q^{1/N}$. If $k\ge N-3$, the $k$ independent short generators give $h\le L^k\le Q$ by Hadamard's inequality. Using \eqref{eq:slab} again,
\[
           \vol_k(E)\lesssim L^{k-1}Q^{10-155}\le Q^{-144}.
\]
This contradicts \eqref{eq:count} for large $Q$, because $0\in E$ and $h$ is bounded below.
\end{proof}

\subsection{Algebraic centers and Fourier decay}
\label{sec:theta}

For the construction and the Fourier estimates we need only that $g$ be close to the identity. We seek two ample divisors meeting at a point $p_0$ whose common zero set avoids a compact set $\mathcal T$ containing the images of $n$ independent complex lines.

Write the first and last $n$ columns of $g$ as complex matrices $B_1,B_2$. In the coordinates given by $B_1$, the periods are $I,\tau=B_1^{-1}B_2$. Indeed, $B_1^*B_1$ and $B_2^*B_2$ are real and $\operatorname{Im}(B_1^*B_2)=I$ by the symplectic condition.
Consequently $\tau=X+\ii Y$ is symmetric with $Y=(B_1^*B_1)^{-1}>0$, and is close to $\ii I$. We keep the original Hermitian norm for all estimates.

Write $z=x+\tau y$ with $x,y\in\R^n$ taken modulo $\Z^n$ on the torus. Put
\[
 T_j=\{y_l=0\bmod 1\text{ for all }l\ne j\},\qquad \mathcal T=\bigcup_{j=1}^nT_j .
\]
Then $v_j=B_1Ye_j$ form a complex basis of $V$, and $q(\C v_j)\subset T_j$ since $\ii Ye_j=\tau e_j-Xe_j$.

Let $\Theta$ be the zero divisor of the Riemann theta function and $\Theta'$ a translate,
\[
 \theta(z,\tau)=\sum_{m\in\Z^n}\exp(\pi\ii m^t\tau m+2\pi\ii m^tz),\qquad\Theta'=\Theta+\tfrac14\tau\one ,\qquad \one=(1,\ldots,1)^t .
\]
Both divisors are ample \cite[\S2]{GH}. At $\tau=\ii I$ the series factors into one-variable theta functions. Each has a unique zero modulo periods at $(1+\ii)/2$, since the terms indexed by $m$ and $-m-1$ cancel there and the divisor has degree one. On $T_j$ only the $j$-th factor can vanish. This requires $y_j=1/2$ for $\Theta$ and $y_j=3/4$ for $\Theta'$. Hence
\begin{equation}\label{eq:separation}
                  \Theta\cap\Theta'\cap\mathcal T=\varnothing
\end{equation}
for all $\tau$ near $\ii I$. Indeed, the marked real torus is compact and normal convergence makes both vanishing conditions closed in the joint variables. Since
$\Theta\cdot\Theta'\cdot\Theta^{n-2}>0$, choose $p_0\in\Theta\cap\Theta'$.

We prescribe the quadratic terms of the local defining equations at $p_0$ to control Fourier decay on small patches. For a measure $\mu$ on $A$ write $\widehat\mu(m)=\int_A\exp(-2\pi i\langle m,x\rangle_\R)\,\dd\mu(x)$, using any lift of $x$ to $V$.

\Needspace{10\baselineskip}
\begin{lemma}\label{lem:patch}
There are finitely many smooth complete intersections $D_j\subset A$ of codimension two disjoint from $\mathcal T$, patches $P_j\subset D_j$, probability measures $\mu_j$ supported on $P_j$ and a constant $c_2>0$ with the following properties.
\begin{enumerate}
\item For every $j$ and every $m\in\Lambda^*$,
\begin{equation}\label{eq:decay}
            |\widehat\mu_j(m)|\lesssim (1+|m|)^{-(N-6)/2}.
\end{equation}
\item For every real subspace $W$ of dimension at most $N-4$ and every complex two-plane $L_0$ one can choose $j$ so that
\begin{equation}\label{eq:choice}
 \inf_{y\in P_j}s_{\min}(\pr_{\N_y}|_{L_0})\ge 2c_2,\qquad |\widehat\mu_j(m)|\le C_b(1+|m|)^{-b}\quad(m\in W\cap\Lambda^*)
\end{equation}
for every positive integer $b$, with uniform constants.
\end{enumerate}
\end{lemma}
\begin{proof}
Fix flat unitary coordinates $(z,\xi)\in\C^{n-2}\oplus\C^2$ at $p_0$ and real numbers $\lambda_1,\ldots,\lambda_{n-2}$. We first construct a smooth complete intersection $D\subset A$ of codimension two, disjoint from $\mathcal T$, with local graph
\begin{equation}\label{eq:jets}
 \xi_1=\sum_a z_a^2+O(|z|^3),\qquad\xi_2=\sum_a\lambda_a z_a^2+O(|z|^3).
\end{equation}

Let $s_1,s_2$ be sections of $L_1,L_2$ defining $\Theta,\Theta'$, respectively. Choose $r$ so that both $L_i^r$ are very ample and set $m=3r$. Sections of $L_i^m$ realize arbitrary two-jets at $p_0$ by taking homogeneous cubics in the embedding coordinates. Changes of local coordinates and frames act invertibly on jets. Cubes of linear forms vanishing at $p_0$ generate $L_i^m$ everywhere else.

Choose $r_i\in H^0(A,L_i^m)$ with two-jets $\xi_1-\sum z_a^2$ and $\xi_2-\sum\lambda_a z_a^2$, respectively. By compactness, $s_i^m+\eta r_i$ have no common zero on $\mathcal T$ for small $\eta\ne0$. Since $m\ge3$, their linear terms are independent and their common zero set has the prescribed jets \eqref{eq:jets}.

Fix these jets. Variations vanishing to order three generate both $L_i^m$ off $p_0$, so the universal pair of equations is submersive there in the section variables. Generic smoothness gives a dense Zariski open set of pairs with smooth intersection off $p_0$. Choose a pair in this set sufficiently close to the original pair to preserve avoidance. The full intersection $D$ is smooth also at $p_0$.

We now choose the coordinates to obtain \eqref{eq:choice}. Extend $W$ to real dimension $N-4$. Choose a complex two-plane $P\subset V$ with $P\cap W=0$ and with $\pr_P|_{L_0}$ invertible. For the first condition, the incidence of a real unit vector of $W$ and a complex two-plane containing it has dimension at most
\[
          (N-5)+2(n-2)=2N-9 < 2N-8=\dim_\R\Gr_\C(2,n).
\]
Its projection is compact of measure zero. The second condition is open and dense by complex linear algebra. Set $T=P^\perp$. On a patch with tangent planes close to $T$, the normal projections in \eqref{eq:choice} are uniformly invertible, and the tangential projections of unit vectors of $W$ have a positive lower bound. Both facts persist for nearby pairs $(W,L_0)$.

Construct $D$ as above in the splitting $T\oplus P$, taking the $\lambda_a$ pairwise distinct. Push a smooth probability density supported in a small ball in $T$ onto the graph \eqref{eq:jets} to obtain $\mu$.

For $m\ne0$ put $\theta=m/|m|$. If the tangential projection of $\theta$ is bounded below, the phase $\phi_\theta(z)=\langle\theta,(z,\xi(z))\rangle_\R$ has gradient bounded away from zero on a small enough ball. Repeated integration by parts gives \eqref{eq:choice}. For a unit normal $\theta$ the quadratic part of the phase is
\[
        \Re\sum_a (\alpha+\beta\lambda_a)z_a^2,\qquad(\alpha,\beta)\ne(0,0).
\]
The real Hessian of $\Re(\gamma z_a^2)$ has determinant $-4|\gamma|^2$. At most one coefficient $\gamma=\alpha+\beta\lambda_a$ vanishes, so the Hessian at zero has rank at least $2(n-3)=N-6$. Choose an invertible block $H_0$ on $d=N-6$ real coordinates. For nearby directions and on a smaller ball the corresponding block $H$ satisfies $\|H-H_0\|\le s_{\min}(H_0)/2$. Finitely many such neighborhoods cover the normal sphere. After shrinking the ball once more, the gradient estimate applies to all remaining directions.

Fix the other variables and write $I$ for the integral in the selected coordinates $u$, with frequency $T_0=2\pi|m|$. In $|I|^2$ use the variables $u$ and $u+h$. Where both amplitudes are nonzero, the segment joining these points stays in the ball. The $u$-gradient of $\phi_\theta(u+h)-\phi_\theta(u)$ is $\int_0^1H(u+th)h\,\dd t$. It differs from $H_0h$ by at most $s_{\min}(H_0)|h|/2$, so its norm is at least $c|h|$. Higher $u$-derivatives of the difference are $O_b(|h|)$.

Integration by parts in $u$, with the trivial bound for $T_0|h|\le1$, bounds the inner integral by $C_b(1+T_0|h|)^{-b}$. Integrating in $h$ with $b>d$ gives $|I|^2\lesssim T_0^{-d}$ for $T_0\ge1$. The remaining variables range over a bounded set, proving \eqref{eq:decay}.

A finite subcover of the compact product of the real and complex Grassmannians gives the patches, $c_2$ and all uniform constants.
\end{proof}

\subsection{Translating the centers}\label{sec:translating}

Independent general translates of finitely many smooth closed subvarieties of $A$ are simultaneously transverse. Indeed, for each subcollection $Y_1,\ldots,Y_r$ consider the proper map
\[
 A\times\prod Y_i\longrightarrow A^r,\qquad (x,(y_i))\longmapsto(x-y_i)_i .
\]
Its differential is surjective exactly when the normal-space condition holds at $x$ for those translates. The critical values form a Zariski closed set by properness and have measure zero by Sard's theorem. Pulling the complements back to the full parameter space and intersecting over all subcollections gives a nonempty Zariski open set.

Let $I=A[d](\C)$ and $S=A^I$ for an integer $d\ge2$ to be chosen. Index the pairs $(D_j,P_j)$ of \cref{lem:patch} by $1\le j\le J$. For $b_{ji}\in A$ take the translates
\begin{equation}\label{eq:centers}
 D_{j,i,u}(t)=D_j+b_{ji}+t_u,\qquad P_{j,i,u}(t)=P_j+b_{ji}+t_u,\quad 1\le j\le J,\quad 1\le i\le k,\quad u\in I .
\end{equation}
Here $t=(t_u)_{u\in I}$ varies in $S$. We will choose $d,k$ and the shifts $b_{ji}$ once and for all. Put $t_*=(u)_{u\in I}$ and $Z_t=\bigcup_{j,i,u}D_{j,i,u}(t)$.

At $t_*$, averaging over $A[d]$ cancels all nonzero frequencies in any fixed bounded range once $d$ is large enough. We choose the shifts $b_{ji}$ to make the incidence estimate uniform near $t_*$.

Near zero the centers avoid $\mathcal T$. By compactness there is an open ball $B_0$ about zero such that all $D_j+b+t'$ with $b,t'\in B_0$ stay a fixed positive distance from $\mathcal T$. Set $K_+=B_0^I$.

\Needspace{8\baselineskip}
\begin{proposition}\label{prop:hit}
Assume \eqref{eq:dioph}. There are choices of $d,k$, points $b_{ji}\in B_0$, a closed ball $K_-$ about $t_*$ with nonempty interior, $c>0$ and $Q_0$ such that the following two properties hold.
\begin{enumerate}
\item The centers in \eqref{eq:centers} are simultaneously transverse for $t$ in a nonempty Zariski open $S^0\subset S$.
\item For every $t\in K_-$, every dyadic $Q\ge Q_0$, every $p\in A$ and every orthonormal complex pair $v,w\in V$ there are $s\in\C$ and a point $y$ of one of the patches in \eqref{eq:centers} satisfying
\begin{equation}\label{eq:near}
|s|\le Q^{160},\qquad\dist(p+q(sv),y)\le2/Q,\qquad s_{\min}(\pr_{\N_y}|_{\C v+\C w})\ge c.
\end{equation}
\end{enumerate}
\end{proposition}

\begin{proof}
All convolutions use Haar probability measure on $A$. For the tuple $t$ set $\nu_t=d^{-N}\sum_{u\in I}\delta_{t_u}$. Then
\[
 \widehat\nu_{t_*}(m)=\one_{d\Lambda^*}(m),\qquad |\widehat\nu_t(m)-\widehat\nu_{t_*}(m)|
       \le 2\pi|m|\max_{u\in I}\dist(t_u,u).
\]
The first identity is character orthogonality and the second follows termwise by taking shortest lifts. Let $\sigma$ be a smooth radial probability density compactly supported in the unit disc in $\C$, and $\rho$ one in the unit ball of $V$. Write $\sigma_{v,R}$ for the pushforward under $s\mapsto q(Rsv)$ and $\rho_\eps$ for the pushforward under $x\mapsto q(\eps x)$. For every positive integer $b$ their Fourier coefficients satisfy
\begin{equation}\label{eq:smoothing}
 |\widehat{\sigma}_{v,R}(m)|\le C_b(1+R|\pr_{\C v}m|)^{-b},\qquad |\widehat{\rho}_{\eps}(m)|\le C_b(1+\eps|m|)^{-b}.
\end{equation}
These bounds follow by integration by parts in the Euclidean sources.

\smallhead{Low frequencies}
Fix a sufficiently large dyadic $Q$ and a unitary frame $v,w$. Put
\[
   \ell=\C v,\quad L_0=\C v+\C w,\quad R=Q^{160},\quad \eps=Q^{-1},\quad L_* = Q^{1/N}.
\]
By \eqref{eq:resonances} in \cref{lem:count} we may apply \cref{lem:patch} with $W=\Span_\R\mathcal R_\ell(L_*,Q)$. For the resulting $j$ consider the probability density
\[
             U_t=\mu_j * \nu_t * \sigma_{v,R} * \rho_\eps .
\]
By the support of the convolution, $U_t(p)>0$ implies that $p+q(sv)$ lies within $\eps$ of some $P_j+t_u$ for $|s|\le R$.

Separate the constant Fourier mode $1$ and the nonzero modes in $\mathcal R_\ell(L_*,Q)$. At $t_*$ the latter have absolute sum at most
\[
        C_{N+2}\sum_{0\ne m\in d\Lambda^*}(1+|m|)^{-N-2}
\]
by \eqref{eq:choice}. Fix $d$ large enough that this is less than $1/8$. For general $t$ the increase is bounded by
\[
  2\pi C_{N+2}\max_u\dist(t_u,u)\sum_{m\in\Lambda^*}|m|(1+|m|)^{-N-2}.
\]
The series converges and the constants are uniform. Thus on a closed ball $K_-$ of positive radius about $t_*$ the sum stays below $1/4$ for all $Q,v,w$ under consideration.

\smallhead{The other frequencies}
Let $E_Q$ denote the remaining Fourier sum for $U_t$. Since $|\widehat\nu_t|\le1$, the following bound is uniform in $t$.
\begin{equation}\label{eq:remainder}
                         \|E_Q\|_2^2\lesssim Q^{-1/N}.
\end{equation}
By Parseval there are three contributions.
\begin{enumerate}
\item For $|m|>Q^2$ use \eqref{eq:smoothing} for $\rho_\eps$ and lattice point counting in Euclidean balls. The sum of squares is bounded by $C_b Q^{2N-2b}$ for $b>N$.
\item For $|m|\le Q^2$ with $|\pr_\ell m|>Q^{-155}$ we have $R|\pr_\ell m|>Q^5$. The sum of squares is $O_b(Q^{2N-10b})$.
\item For $L_*<|m|\le Q^2$ with $|\pr_\ell m|\le Q^{-155}$ use dyadic shells $L/2<|m|\le L$ with $L=Q^2, Q^2/2,\ldots$ down to the last shell that meets this range. The contribution per shell is at most
\[
               C L^{N-7} L^{-(N-6)}=C L^{-1}
\]
by \eqref{eq:resonances} and \eqref{eq:decay}. Their sum is $O(L_*^{-1})$.
\end{enumerate}
Taking $b=N+2$ proves \eqref{eq:remainder}. Since $|E_Q|\ge3/4$ wherever $U_t=0$, the zero set of $U_t$ has Haar measure at most $C Q^{-1/N}$ for large $Q$, uniformly in the frame and $t\in K_-$.

\smallhead{Choosing the shifts}
Give the space of parameters in $K_-$ the maximum metric. Choose
\[
     k>162N^2(3+d^N)
\]
and choose the $b_{ji}$ independently with normalized Haar measure on $B_0$. For fixed $(p,v,w,t)$ and $Q$, the index $j$ is independent of the shifts. Restricting Haar measure to $B_0$ costs a factor of at most the reciprocal of its measure per sample. Thus the probability that $U_t(p-b_{ji})=0$ for every $1\le i\le k$ is at most $(C_{B_0} Q^{-1/N})^k$.

Take a $Q^{-162}$-net in the product of $A$, the space of frames and $K_-$. Their real dimensions are at most $N,2N,Nd^N$. The union bound for failure at some net point is
\[
                  O\big(Q^{162N(3+d^N)-k/N}\big).
\]
The sum over dyadic $Q$ converges. By Borel--Cantelli, almost every choice works at every net point for all large dyadic $Q$. For an arbitrary tuple, take $s$ from the nearest net point and translate the corresponding patch point. The extra distance is at most $(2+Q^{160})Q^{-162}\le Q^{-1}$ for large $Q$. Translation preserves normal spaces, and changing the frame alters the least singular value by at most $2Q^{-162}$. This proves \eqref{eq:near} with $c=c_2$ and one $Q_0$ for all $t\in K_-$.

Almost every choice also makes the $D_j+b_{ji}$ simultaneously transverse. Fix one satisfying both requirements. Group any subcollection of \eqref{eq:centers} by $u$. Before translation by $t_u$, each group has empty intersection or smooth intersection of the expected codimension. General independent translates of the nonempty intersections are simultaneously transverse by the argument above. Since each normal quotient is the direct sum of those in its group, the same holds for the original centers. Intersecting the finitely many resulting Zariski open sets proves the first assertion.
\end{proof}

\section{From incidence to uniform Jacobian bounds}\label{sec:jacobian}

For $402\le p\le n$, a holomorphic $p$-ball in $A$ with sufficiently large Jacobian must meet some center transversely. We use only \eqref{eq:near}, so simultaneous transversality of the centers is unnecessary.

Fix $t\in K_-$. A holomorphic map $f\colon\Omega\to V$ on a domain $\Omega\subset\C^m$ is \emph{admissible} if $q\circ f$ meets no center $D=D_{j,i,u}(t)$ transversely. Equivalently, the differential has rank at most one in the normal space at every point over $D$. Holomorphic precomposition preserves admissibility.

\medskip\noindent\emph{A local observation.}
Let $\eps=1/Q$ and let $p,v,w,s,y$ satisfy \eqref{eq:near}. Suppose a holomorphic two-variable map in $A$ has, in flat coordinates near $y$, the expression
\begin{equation}\label{eq:nearplane}
 b+\zeta_1v+\zeta_2w+E(\zeta),\qquad |b|\le2\eps,\quad\sup_{|\zeta|\le K\eps}|E(\zeta)|=o(\eps),
\end{equation}
where $y$ is the origin and $b$ represents $p+q(sv)-y$. Fix $K>16/c$. For small $\eps$ the map meets $D$ transversely. Indeed, $D$ has a local defining map $z\mapsto\pr_{\N_y}z+O(|z|^2)$ with uniform bounds and radius, since all patches are translates of finitely many compact ones. Compose with \eqref{eq:nearplane}, set $\zeta=\eps\xi$ and divide by $\eps$ to obtain
\[
 B\xi+b_0+o(1),\qquad \|B^{-1}\|\le1/c,\quad |b_0|\le2.
\]
By Cauchy's estimates the error tends to zero in $C^1$ on $|\xi|\le K/2$. The contraction mapping theorem gives a zero with invertible derivative in the smooth chart of the patch.

\begin{lemma}\label{lem:second}
Fix $C_0\ge1$. Suppose that $f\colon\B^n\to V$ is admissible for $t\in K_-$, $M=\|\dd f_0\|$, and $\sup_{\B^n}\|\dd f\|\le C_0M$. For all sufficiently large $M$, uniformly in $t$, the second singular value satisfies
\[
                     s_2(\dd f_0)\le M^{-1/400}.
\]
\end{lemma}
\begin{proof}
Suppose the bound fails along a sequence with $M\to\infty$. All local estimates and the constants in \cref{prop:hit} are uniform in $t$. Choose unitary coordinates from a singular value decomposition at $0$, with first target vector $v_0$. The map
\[
 z\longmapsto\big((f_1(z)-f_1(0))/M,z_2,\ldots,z_n\big)
\]
has derivative $I$ at zero and uniformly bounded second derivatives on the half ball. On a fixed small ball its derivative differs from $I$ by at most $1/2$, so contraction gives a holomorphic inverse on a smaller fixed ball. In the new coordinates restrict $f$ to
$(s/M,u,0,\ldots,0)$ and write
\[
       F(s,u)=f(0)+s v_0+G(s,u),\qquad G(s,u)\in v_0^\perp.
\]
On $|s|<2aM,\ |u|<2a$, for a fixed $a>0$, we have $|G|\lesssim M$ and $|G_u(0,0)|=s_2(\dd f_0)$. On the smaller bidisc $|s|<aM,\ |u|<a$ we have
\begin{equation}\label{eq:cauchy}
      |G_s|\lesssim1,\qquad |G_{ss}|\lesssim M^{-1},\qquad |G_u|\lesssim M.
\end{equation}

\medskip\noindent\emph{Selecting the transverse scale.}
In normalized coordinates $(s/M,u)$ maximize $d^{10000}|G_u|$, where $d=\min(a-|s|/M,a-|u|)$. Let $(s_0,u_0)$ be a maximizer, $\delta$ its $d$-value, and $B=|G_u(s_0,u_0)|$. Comparison with the origin and \eqref{eq:cauchy} give
\[
 B\ge M^{-1/400},\qquad\delta\gtrsim M^{-(1+1/400)/10000}\gtrsim M^{-1/9000}.
\]
Maximality gives $|G_u|\le 2B$ on the normalized polydisc of radius $\delta/20000$ about $(s_0,u_0)$. On the concentric half polydisc, Cauchy's estimates give
\begin{equation}\label{eq:mixed}
     |G_{su}|\lesssim B/(M\delta),\qquad|G_{uu}|\lesssim B/\delta.
\end{equation}
Let $a_1=F_s(s_0,u_0)$, $a_2=F_u(s_0,u_0)$ and $v=a_1/|a_1|$. The vector $a_1$ has $v_0$-component one and bounded norm. The vector $a_2$ is orthogonal to $v_0$ and has norm $B$.
Put $\alpha=\langle a_2,v\rangle$, using the convention that the inner product is linear in the first variable. Then
\[
 |\alpha|^2\le B^2(1-|a_1|^{-2}),\qquad\beta:=|a_2-\alpha v|\ge B/|a_1|.
\]
Thus $w=(a_2-\alpha v)/\beta$ is defined and $\beta\gtrsim B$.

\medskip\noindent\emph{Using the long direction.}
Choose a dyadic $Q$ with $M^{1/350}\le Q<2M^{1/350}$ and set $R=Q^{160}$, $\eps=1/Q$. Apply \eqref{eq:near} with $p=q(F(s_0,u_0))$ and the pair $v,w$, calling the resulting time $s_*$. For $|\zeta|\le K\eps$ solve the linear equation
\[
 a_1 h+a_2 k=(s_*+\zeta_1)v+\zeta_2 w.
\]
Explicitly,
\[
   k=\zeta_2/\beta,\qquad h=(s_*+\zeta_1-\alpha k)/|a_1|.
\]
These increments depend holomorphically on $\zeta$, with $|h|\lesssim R$ and $|k|\lesssim\eps/B$. Since $R/(M\delta)\to0$ and $\eps/(B\delta)\to0$, the segment of integration stays in the polydisc of \eqref{eq:mixed}. By \eqref{eq:cauchy}--\eqref{eq:mixed} the first-order Taylor remainder for $F(s_0+h,u_0+k)$ is bounded by a constant times
\[
         R^2/M+R\eps/(M\delta)+\eps^2/(B\delta)=o(\eps).
\]
Indeed, after division by $\eps$ the three terms are respectively $O(M^{-29/350})$, $O(M^{-34193/63000})$ and $O(M^{-31/126000})$. In particular, the last exponent is $-1/350+1/400+1/9000<0$. After applying $q$ and using flat coordinates at the patch point
supplied by \eqref{eq:near}, we obtain \eqref{eq:nearplane}, contradicting admissibility.
\end{proof}

To apply \cref{lem:second} on $\B^p$, precompose with the coordinate
projection $\B^n\to\B^p$. This preserves admissibility, the derivative
norm and the two largest singular values.

\Needspace{7\baselineskip}
\begin{proposition}\label{prop:jac}
There is a constant $C>0$ such that
\[
        \big\|{\textstyle\bigwedge^p}\dd f_0\big\|\le C
\]
for $402\le p\le n$, $t\in K_-$ and every $f\colon\B^p\to V$ admissible for $t$.
\end{proposition}
\begin{proof}
It suffices to bound each coordinate minor, since the squared norm is
the sum of their squared absolute values. Fix $p$ and a coordinate
projection $P\colon V\to\C^p$. Write
\[
 J_f=\det(P\,\dd f),\qquad T_f=J_f^a\,\dd f,\qquad a=401,\qquad d=ap+1.
\]
The decay in \cref{lem:second} offsets the largest singular value provided $a(p-1)/400>1+a$. At $p=402$ this reduces to $a>400$, so $a=401$ works throughout.

Suppose $|J_g(0)|\to\infty$ along a sequence of admissible maps, allowing
$t$ to vary in $K_-$. Then $\|T_g(0)\|\to\infty$ since
$|J_g(0)|\le\|\dd g_0\|^p$. Maximize $(1/2-|z|)^d\|T_g(z)\|$ on the
closed half ball at $z_0$, put $\rho=1/2-|z_0|$ and set
$f(\xi)=g(z_0+\rho\xi/2)$. This map is admissible. Since
$T_f(\xi)=(\rho/2)^d T_g(z_0+\rho\xi/2)$, comparison with the
maximum gives
\[
 K_0:=\|T_f(0)\|\ge 4^{-d}\|T_g(0)\|\longrightarrow\infty,
 \qquad \sup_{\B^p}\|T_f\|\le 2^d K_0 .
\]
Choose unit vectors $u,v$ with $|\langle T_f(0)u,v\rangle|=K_0$.
Cauchy estimates for this coefficient give $\|T_f(z)\|\ge K_0/2$ on
a ball of fixed radius $r_0>0$. Thus $J_f$ has no zeros there.

Write $L=\|\dd f_0\|$. Then $K_0=L|J_f(0)|^a\le L^d$, so $L\to\infty$.
Since $\det(P T_f)=J_f^d$, the function
\[
        U(z)=\log\frac{(2^d K_0)^p}{|J_f(z)|^d}
\]
is nonnegative and pluriharmonic on this ball. For $K_0\ge1$,
\[
 U(0)=pd\log 2+p\log L-\log|J_f(0)|
       \le pd\log 2+(p+1/a)\log L.
\]
Harnack's inequality on each complex line through zero gives
\[
   |U(z)-U(0)|\le\frac{2|z|}{r_0-|z|}U(0)\qquad (|z|<r_0).
\]
On the ball of radius $r=c_0/(1+\log L)$, with $c_0>0$ fixed and small,
$|J_f|$ is therefore comparable to $|J_f(0)|$. Dividing $T_f$ by $J_f^a$
gives $\sup_{|z|<r}\|\dd f_z\|\le C_0 L$ with $C_0$ fixed.

Apply \cref{lem:second} to $f(r\,\cdot)$, for which $M=rL\to\infty$.
Then $s_2(\dd f_0)\le r^{-1}(rL)^{-1/400}$. Since
$|J_f(0)|\le Ls_2(\dd f_0)^{p-1}$, we obtain
\[
 K_0\le L^{1+a}s_2(\dd f_0)^{a(p-1)}
     \le L^{1+a-a(p-1)/400}\,r^{-(1+1/400)a(p-1)}\longrightarrow0 .
\]
Indeed $1+a-a(p-1)/400\le-1/400$ for $p\ge402$, while $r^{-1}$
grows only logarithmically. This contradicts the normalization.
\end{proof}

\section{Moving the centers on a fixed abelian variety}
\label{sec:construction}

We join two open sets of translations by an algebraic curve. On one set the Jacobian bound holds uniformly. On the other a single dominating map avoids all the centers. This gives \cref{thm:main} and, by following the successive blowups, \cref{cor:oka}.

\begin{proposition}\label{prop:blowups}
Take $g$ as in \cref{sec:theta} satisfying \eqref{eq:dioph} and choose the translations as in \cref{prop:hit}.
\begin{resultparts}
\item\label{itm:blow-family} Over $S^0$ the fiber product of the blowups of $A\times S^0$ along the centers in \eqref{eq:centers} defines a smooth projective family $\mathcal Y\to S^0$ with irreducible fibers. Each projection $\mathcal Y_t\to A$ is a composition of blowups along smooth centers of codimension two and is an isomorphism over $A\setminus Z_t$.
\item\label{itm:blow-bound} The Euclidean open set $U_-=\operatorname{int}(K_-)\cap S^0(\C)$ is nonempty. For $t\in U_-$ the projections $\mathcal Y_t\to A$ satisfy \eqref{eq:ball} with a common constant.
\end{resultparts}
\end{proposition}
\begin{proof}
For \cref{itm:blow-family}, each relative center is a translate of $D_j\times S^0$ over $S^0$. Thus each blowup is a translated product and restricts on every fiber to the blowup of the corresponding center. Their fiber product over $A\times S^0$ is projective.

At each point of $A\times S^0$, the centers through it have defining functions with independent differentials in the fiber directions. By the implicit function theorem we can use these functions as disjoint pairs of relative coordinates. Locally the fiber product blows up the origin in each pair independently. Successive blowups give the same charts in any order, since the next strict transform is the full inverse image of its center, still smooth of relative codimension two. The identifications agree off the centers and hence glue.

These charts give smoothness of relative dimension $n$. The irreducible open set $A\setminus Z_t$ lifts isomorphically and is dense in each fiber chart, so $\mathcal Y_t$ is irreducible.

For \cref{itm:blow-bound}, $U_-$ is nonempty since $S^0$ is Euclidean dense in $S$. Fix $t\in U_-$ and write $\pi\colon X=\mathcal Y_t\to A$. For $402\le p\le n$ and $h\colon\B^p\to X$ holomorphic, lift $\pi\circ h$ to $f\colon\B^p\to V$ by simple connectivity.

Near any center $D=\{a=b=0\}$, the pullbacks of $a,b$ satisfy $b=\lambda a$ or $a=\lambda b$ locally for some holomorphic $\lambda$, since $\pi$ factors through $\Bl_D A$. Their differentials are dependent over $D$. Thus $f$ is admissible. By \cref{prop:jac}, uniformly in $t$, $p$ and $h$,
\[
  \big\|{\textstyle\bigwedge^p}\dd(\pi\circ h)_0\big\|
   =\big\|{\textstyle\bigwedge^p}\dd f_0\big\|\le C .\qedhere
\]
\end{proof}

The same dilation argument applies to both families. Let $\pi\colon X\to A$ be a birational morphism satisfying \eqref{eq:ball}. Every holomorphic map $F\colon\Delta^{p-1}\times\C\to X$ satisfies
\begin{equation}\label{eq:cylinder}
     \rk\dd(\pi\circ F)<p \qquad (402\le p\le n).
\end{equation}
Indeed, fix $(u,w)\in\Delta^{p-1}\times\C$ and choose $\eta>0$ with $u+\eta\Delta^{p-1}\subset\Delta^{p-1}$. Applying \eqref{eq:ball} to the maps $(z',z_p)\mapsto F(u+\eta z',w+Rz_p)$ on $\B^p$ gives
\[
  \eta^{p-1}R\big\|{\textstyle\bigwedge^p}\dd(\pi\circ F)_{(u,w)}\big\|\le C
  \qquad(R>0).
\]
Letting $R\to\infty$ proves \eqref{eq:cylinder}. For $p=n$ this also gives $\rk\dd F<n$ everywhere, since the image of the full-rank locus of $F$ would otherwise contain an open set meeting $X\setminus\operatorname{Exc}(\pi)$.

For $K_+$ we need a full-rank entire map staying close to a union of complex lines. We will use the same construction in \cref{sec:conjugate}.

\Needspace{7\baselineskip}
\begin{lemma}\label{lem:combine}
Let $v_1,\ldots,v_r$ be linearly independent vectors in a Hermitian space $V$. For every $\eps>0$ there is a holomorphic map $G_r\colon\C^r\to\Span_\C(v_1,\ldots,v_r)$ of rank $r$ at zero with $G_r(0)=0$ and
\[
  \dist\Bigl(G_r(z),\bigcup_{j=1}^r\C v_j\Bigr)<\eps\qquad(z\in\C^r).
\]
\end{lemma}
\begin{proof}
We first normalize a Fatou--Bieberbach map. For $d\ge2$, Buzzard \cite[proof of Theorem~2.5 and Remark~2.7]{Buzzard} constructs a Fatou--Bieberbach domain $D$ containing zero in
\[
 \Omega_d=\{(s,u)\in\C\times\C^{d-1}:\|u\|_\infty<1+|s|\}.
\]
Given a biholomorphism $F\colon\C^d\to D$, set $a=F^{-1}(0)$. Then
$\Phi_d(z)=F\bigl(a+(\dd F_a)^{-1}z\bigr)$ maps $\C^d$ into $\Omega_d$, fixes zero and has derivative $I$ there.

Start with $G_1(s)=sv_1$. For the induction step take $G_r$ with tolerance $\eps/2$ and put
\[
 H(s)=\frac{1-e^{-s}}s,\qquad H(0)=1,\qquad (1+|s|)|H(s)|\le4\quad(\Re s\ge0).
\]
The estimate follows from $H(s)=\int_0^1 e^{-ts}\,\dd t$ for $|s|\le1$ and the quotient formula otherwise. On $\Omega_{r+1}$ consider the map
\[
 (s,u)\longmapsto G_r\bigl(\alpha H(s)u\bigr)+\beta(e^s-1)v_{r+1}.
\]
Choose $\beta>0$ with $2\beta\|v_{r+1}\|<\eps/2$. For $\Re s<0$ the second term then has norm less than $\eps/2$, so the sum lies within $\eps$ of the first $r$ lines. For $\Re s\ge0$ the argument of $G_r$ has sup norm at most $4\alpha$. Since $G_r(0)=0$, taking $\alpha>0$ small puts the sum within $\eps/2$ of $\C v_{r+1}$. Precomposing with $\Phi_{r+1}$ gives $G_{r+1}$ with differential at zero
\[
 (s,u)\longmapsto \alpha\,\dd(G_r)_0(u)+\beta s v_{r+1}.
\]
This has rank $r+1$ by independence of the directions.
\end{proof}

\Needspace{8\baselineskip}
We next relate dominability to BOP. In normalized period coordinates write $A=A_\tau=\C^n/(\Z^n+\tau\Z^n)$ and let $R=\R^n/\Z^n\subset A_\tau$ be the real torus. A lift of $R$ to one fiber gives a homotopy class in every fiber that detects failure of BOP whenever the fiber is nondominable.

\begin{lemma}\label{lem:torus}
Let $f\colon\mathscr M\to P$ be a proper holomorphic submersion over
a connected complex manifold, with fibers of dimension $n$. Let
$\pi\colon\mathscr M\to A_\tau$ be holomorphic, with $\tau$ fixed.
If $R\hookrightarrow A_\tau$ lifts smoothly to one fiber, then for
each $p\in P$ there is a continuous map $(\C^*)^n\to M_p=f^{-1}(p)$
whose homotopy class can have a holomorphic representative only if
$M_p$ is dominable.
\end{lemma}

\begin{proof}
Use Ehresmann's fibration theorem to transport the lift along a smooth path to $M_p$. Write $u\colon R\to M_p$ for the resulting map and $\pi_p=\pi|_{M_p}$. Projection along the path gives a homotopy from the inclusion of $R$ to $\pi_p\circ u$.

For the invariant form $\omega=\dd z_1\wedge\cdots\wedge\dd z_n$ in
normalized period coordinates on $A_\tau$ we obtain
\begin{equation}\label{eq:torusperiod}
 \int_R u^*\pi_p^*\omega
       =\int_{\R^n/\Z^n}\dd x_1\wedge\cdots\wedge\dd x_n=1 .
\end{equation}
Identify $R$ with the unit torus in $(\C^*)^n$ via $x\mapsto(\exp(2\pi\ii x_j))_j$. Compose the radial retraction with $u$. If $F$ is a holomorphic representative, closedness of $\omega$ gives the same period on $R$. Thus $(\pi_p\circ F)^*\omega$ is nonzero somewhere, and composing $F$ with the exponential covering $\C^n\to(\C^*)^n$ gives a dominating map.
\end{proof}

\begin{proof}[Proof of \cref{thm:main}]
Choose $g$ satisfying \eqref{eq:dioph} close enough to the identity for \eqref{eq:separation}. With $\mathcal T$ as in \cref{sec:theta}, apply \cref{prop:hit,prop:blowups} to obtain the family $\mathcal Y\to S^0$. By \cref{prop:blowups}\cref{itm:blow-bound} and \eqref{eq:cylinder} with $p=n$, the uniform bound and rank assertion hold on $U_-$. The set $U_+=K_+\cap S^0(\C)$ is nonempty and Euclidean open by density of $S^0$.

On $U_+$ the distance from $Z_t$ to $\mathcal T$ has a positive lower bound. For the basis $v_j=B_1Ye_j$ of \cref{sec:theta}, apply \cref{lem:combine} with $\eps$ smaller than this bound. Since $q$ does not increase distances and $q(\C v_j)\subset\mathcal T$,
the map $G=q\circ G_n$ misses every $Z_t$ for $t\in U_+$. The real torus given by $y=0$ lies in every $T_j$, so it too misses $Z_t$. The map $G$ has rank $n$ at zero and lifts into the isomorphism locus of each fiber. Thus $U_+\cap U_-=\varnothing$.

Choose one point of each $U_\pm$. Blow up $S$ at these two points and take a general complete intersection curve in a very ample embedding of the blowup. Bertini gives a smooth irreducible projective curve $\overline T$. It meets both exceptional divisors,
since each has positive degree in this embedding. Write $u\colon\overline T\to S$ for the induced map and put
\[
   T=u^{-1}(S^0),\qquad V_\pm=u^{-1}(U_\pm),\qquad\mathcal X=\mathcal Y\times_{S^0} T .
\]
Both $V_\pm$ are nonempty and Euclidean open. Base change gives $\Pi$ with centers at $u(t)$ and preserves the common bound on $V_-$ and the common map on $V_+$.

Each $X_t$ is smooth, connected and birational to $A$ by \cref{prop:blowups}. Thus $\kappa(X_t)=\kappa(A)=0$. The meromorphic map $\pi_t^{-1}\circ q$ from $\C^n$ is locally biholomorphic over $A\setminus Z_t$, so $X_t$ is special by \cite[Notation~8.1 and Corollary~8.11]{Campana}.
The complex Lie group $A$ is Oka \cite[Proposition~5.6.1]{Forstneric}. Bimeromorphic invariance of the Oka-1 property \cite[Corollary~3.2]{FL} therefore gives Oka-1 for every $X_t$. Interpolation at two points of $\C$ joins any two points of $X_t$ by an entire curve, since a path between them gives a continuous map constant near the two source points.

Fix $s\in V_+$ and $t\in V_-$. Since $R$ misses $Z_s$, it lifts to $X_s$. Transport the lift along $T$ by \cref{lem:torus}. By \eqref{eq:torusperiod}, a holomorphic representative of the resulting class on $X_t$ would dominate $X_t$ after passage to the universal cover, contradicting \eqref{eq:ball}. Since $(\C^*)^n$ is Stein, $X_t$ fails BOP.
\end{proof}

\begin{proof}[Proof of \cref{cor:oka}]
Fix $t\in V_-$. By \cref{prop:blowups}\cref{itm:blow-family} we can
write $\pi_t$ as a sequence
\[
      X_t=M_r\longrightarrow M_{r-1}\longrightarrow\cdots
                       \longrightarrow M_0=A
\]
of blowups along smooth algebraic centers of codimension two.
Blowing up disjoint components separately, we may take each center
$D_j\subset M_{j-1}$ to be connected.

Let $j_{\mathrm{Oka}}$ and $j_{\mathrm{BOP}}$ be the first indices where the respective properties fail. Since $M_0=A$ is Oka, $X_t$ fails BOP by \cref{thm:main}\cref{itm:main-rank}, and every Oka manifold satisfies BOP, we have
\[
                1\le j_{\mathrm{Oka}}\le j_{\mathrm{BOP}}\le r.
\]
For \cref{itm:blow}, take $j=j_{\mathrm{Oka}}$, $M=M_{j-1}$ and $D=D_j$.
Then $M$ is Oka and $\Bl_D M=M_j$ is not. Since $D$ has codimension two,
$M\setminus D$ is Oka-1 by \cite[Corollary~2.9]{AF}. If $E_j$ is the
exceptional divisor in $M_j$, then $M_j\setminus E_j\simeq M\setminus D$.
Were this complement Oka, \cite[Theorem~1.12]{ADGWX} would make $M_j$ Oka,
contrary to the choice of $j$.

For \cref{itm:bop-blow}, take $j=j_{\mathrm{BOP}}$. Then $M_{j-1}$ satisfies
BOP and $\Bl_{D_j}M_{j-1}=M_j$ fails BOP. The argument leaves open
whether the two indices coincide.
\end{proof}

\section{The Oka locus as the periods vary}\label{sec:deform}

We now vary $\tau$ in Siegel space $\HH_n=\{\tau\in\Sym_n(\C):\operatorname{Im}\tau>0\}$, where $\Sym_n$ denotes symmetric matrices. The marking
\[
  (\R^n/\Z^n)^2\xrightarrow{\ \sim\ }A_\tau,\qquad
  (x,y)\longmapsto[x+\tau y]
\]
identifies the first factor $y=0$ with the real torus $R$ of \cref{lem:torus} in each $A_\tau$.

\smallhead{Oka fibers at a dense set of periods}
Let $\rho\colon Y\to A$ be any birational morphism from a smooth connected projective variety to an abelian $n$-fold. Suppose $A$ is isogenous to $E^n$, with $E=\C/(\Z+\ii\Z)$. We claim that $Y$ is Oka.

Choose a closed algebraic subset $Z\subset A$ of codimension at least two over whose complement $\rho$ is an isomorphism. Such a set exists by normality of $A$ \cite[Tag 0BFP]{Stacks}. An isogeny $E^n\to A$ carries the coordinate factors to elliptic subgroups $E_1,\ldots,E_n$ whose tangent lines span. Each $Z+E_j$ is algebraic of dimension at most $n-1$. Put $U=A\setminus\bigcup_j(Z+E_j)$. For $0\ne v_j\in T_0 E_j$ consider
\[
  h_j\colon U\times\C\longrightarrow Y,\qquad
  h_j(a,z)=\rho^{-1}\bigl(a+[zv_j]\bigr).
\]
These maps are holomorphic since $a+E_j$ misses $Z$. Identify $U$ with its lift. Then $h_j(a,0)=a$ and the vectors $\partial_z h_j(a,0)=v_j$ form a basis. Restrictions to discs of increasing radii agree on each smaller disc, giving the local elliptic property on $U$ \cite[Definition~1.6]{ADGWX}. The complement of $U$ in $Y$ is a proper analytic subset and hence has zero $(2n-1)$-dimensional Hausdorff measure. By \cite[Theorem~1.11]{ADGWX}, $Y$ is Oka.

This applies whenever $\tau\in\HH_n$ has entries in $\Q(\ii)$. Indeed, $\Z^n+\tau\Z^n$ is then commensurable with $\Z[\ii]^n$. These periods include $\tau_0=\ii I_n$ and are dense in every ball in $\HH_n$.

\subsection{The relative construction}

Work over a ball $B\subset\HH_n$ centered at $\tau_0=\ii I_n$, shrinking it as needed. The marked family $\mathscr A\to B$ is projective. A high power of the relatively ample theta bundle embeds it in a projective bundle, trivial over a smaller ball.

Use the Hermitian metric of the polarization. In unitary coordinates the marked lattice has a smoothly varying symplectic basis $g(\tau)$. In the notation of \cref{sec:theta}, take $B_1=Y^{-1/2}$ and $B_2=B_1\tau$ for $Y=\operatorname{Im}\tau$.

\smallhead{The patches}
Apply \cref{lem:patch} on $A_{\tau_0}$. Its construction is independent of \eqref{eq:dioph}. Each $D_j$ is cut out by sections of $L_1^m$ and $L_2^m$, where $L_1,L_2$ come from the relative theta divisor and its translate
by the section $[\tau\one/4]$. The sections defining the centers at
$\tau_0$ extend holomorphically over a smaller ball. Indeed the
positive powers used there have vanishing higher cohomology and
constant $h^0$ by Kodaira vanishing and Riemann--Roch, so their
direct images are vector bundles compatible with base change.
The relative intersections $D_j(\tau)$ remain smooth of codimension two by properness and the implicit function theorem.
They still miss the compact set $\mathcal T$ of \cref{sec:theta},
which is fixed in the marking.

The graph charts in \cref{lem:patch} persist on smaller compact domains and transport the probability densities. Choose a finite cover by neighborhoods on whose closures the projection and gradient bounds remain strict and the selected Hessian blocks remain invertible. The graphs vary smoothly with all derivatives on compact sets, so these bounds persist as the periods vary. Integration by parts gives \eqref{eq:decay} and \eqref{eq:choice} with common constants, even as the base points move.

\smallhead{A uniform choice of parameters}
Use the marking to view the translation parameters as points of one
fixed real torus. By compactness we can take the same ball $B_0$ in
the proof of \cref{prop:hit} for all periods. The dual lattices are
uniformly comparable to $\Z^N$ in the marked bases. Consequently
\[
 \sup_{\tau\in B}\sum_{0\ne m\in d\Lambda_\tau^*}(1+|m|)^{-N-2}
       =O(d^{-N-2}),\qquad
 \sup_{\tau\in B}\sum_{m\in\Lambda_\tau^*}|m|(1+|m|)^{-N-2}<\infty .
\]
The low-frequency argument of \cref{prop:hit} now fixes one torsion
order $d$ and one closed ball $K_-$ about the marked torsion tuple
$t_*$. Set $I=(\tfrac1d\Z/\Z)^N$ and $K_+=B_0^I$. Fix
$k>162N^2(3+d^N)$ as in that proof. All balls in the marking may be
taken small enough to respect the metric estimates, since the flat
metrics are uniformly equivalent.

\smallhead{Two transverse configurations}
First work at $\tau_0$. Choose a tuple $b^0=(b^0_{ji})\in B_0^{Jk}$
such that the centers $D_j(\tau_0)+b^0_{ji}$ are simultaneously
transverse. The argument in \cref{sec:translating}, grouping the
centers by $u$ as in the proof of \cref{prop:hit}, shows that the full collection \eqref{eq:centers} is simultaneously transverse for a dense Zariski open set of tuples $t$.
Choose two such tuples
\[
              t^-\in\operatorname{int}K_-,\qquad t^+\in K_+ .
\]
After shrinking $B$ there is an open neighborhood $W$ of $b^0$ in
$B_0^{Jk}$ on which both choices remain transverse for every
$\tau\in B$. Indeed for each subcollection failure is a closed rank
condition on its intersection, and projection from the abelian family
is proper. Up to this point no lattice estimate has been used.

\subsection{Almost every period}

The period map $\Sp(N,\R)\to\HH_n$ is a smooth submersion whose fibers are left $\mathrm U(n)$-orbits. Condition \eqref{eq:dioph} is constant on each orbit. Since Haar measure is equivalent to Lebesgue measure in local product coordinates, \cref{lem:generic} gives \eqref{eq:dioph} for $g(\tau)$ at almost every $\tau\in B$.

Fix such a period. The estimates of \cref{lem:count} apply from a scale
which may depend on $\tau$. For independent Haar shifts $b_{ji}$ in
$B_0$, the argument of \cref{prop:hit} bounds the probability that
the construction fails at some point of the scale-$Q$ net by
\[
                  C_\tau Q^{162N(3+d^N)-k/N}.
\]
Summing over dyadic $Q$ and applying Borel--Cantelli gives \eqref{eq:near} for almost every $b$, all sufficiently large dyadic scales and every $t\in K_-$, in particular $t^-$. The starting scale may depend on $\tau$.

To choose one tuple $b$ for almost every period, we check measurability in $(\tau,b)$ at $t^-$. Fix the scale and a positive angle bound. For each point and frame, the existence of $s$ and $y$ in \eqref{eq:near} is a closed condition. Indeed, the times and patch parameters range over compact sets, and the distance and singular value vary continuously in marked coordinates. Intersect these closed sets over all points and frames. The integer starting scale and positive rational angle bound require only countable unions and intersections.

The marking fixes Haar measure. By Fubini, almost every $b\in W$ gives \eqref{eq:near} at $t^-$ for almost every period. Fix one such $b$.

\begin{proof}[Proof of \cref{thm:periodfamily}]
Use the configuration $t^-$. Each marked translation $(x,y)$ defines
a holomorphic section $\tau\mapsto[x+\tau y]$, so the translated
centers are smooth over $B$. Let $\mathscr Y$ be the fiber product
of their blowups over $\mathscr A$. The relative coordinates of
\cref{prop:blowups}\cref{itm:blow-family} give smoothness over $B$ and identify each
$\rho_\tau\colon Y_\tau\to A_\tau$ with a sequence of blowups along
smooth centers of codimension two. In particular the fibers are connected.

To see projectivity over $B$, let $H$ be the relative theta bundle.
Each center $D$ is cut out by sections of two line bundles $L_1,L_2$,
so $L_1^{-1}\oplus L_2^{-1}$ surjects onto its ideal $\mathcal I_D$.
For $m$ large, both $H^m\otimes L_i^{-1}$ are globally generated on
the central fiber and have vanishing higher cohomology there. By base
change their generating sections extend, and by properness they still
generate after shrinking $B$. Thus $\mathcal I_D\otimes H^m$ is generated
by finitely many sections. They generate the twisted Rees algebra
$\bigoplus_{\ell\ge0}\mathcal I_D^\ell\otimes H^{m\ell}$ in degree one,
giving a closed embedding $\Bl_D\mathscr A\hookrightarrow
\mathscr A\times\PP^{N_D}$. Combining these embeddings with the relative
theta embedding and the Segre embedding proves the claim.

As in the proof of \cref{thm:main}, each $Y_\tau$ is special and Oka-1, with $\kappa(Y_\tau)=0$, since it is birational to $A_\tau$.

Let $B'$ be the full-measure set of periods satisfying \eqref{eq:dioph} and, at $t^-$, \eqref{eq:near} for all large dyadic scales. For $\tau\in B'$ the proof of \cref{prop:blowups}\cref{itm:blow-bound} gives \eqref{eq:ball} for $402\le p\le n$ with a constant depending on $\tau$.

Fix $\tau\in B'$. The locus of simultaneous transversality in the irreducible translation space is Zariski open and contains $t^\pm$, hence is connected. At $t^+$ the centers miss $R\subset\mathcal T$. Transport the lift of $R$ to the fiber at $t^-$ by \cref{lem:torus}. Since \eqref{eq:ball} rules out dominability, the resulting class of maps $(\C^*)^n\to Y_\tau$ has no holomorphic representative. Thus $Y_\tau$ fails BOP.

The elliptic subgroups used at the start of \cref{sec:deform} give the Oka property for every period in $B$ with entries in $\Q(\ii)$. These periods are dense and include $\tau_0$. The Oka locus is a $G_\delta$ by L\'arusson \cite[Corollary~8]{Larusson} and has measure zero by the preceding paragraph.
\end{proof}

Finally, polar coordinates and disintegration of spherical measure along the unit circles in complex lines through $\tau_0$ show that $(B\setminus B')\cap L$ has area zero for almost every such line $L$. This gives no density assertion on individual discs.

\Needspace{9\baselineskip}
\section{Pseudovolume and intermediate hyperbolicity}\label{sec:volume}

Fix $\pi\colon X\to A$ as in \cref{thm:volume}. Write $q\colon V\to A=V/\Lambda$ for the quotient map and $Z$ for the union of the centers. Then $\pi$ identifies $U=X\setminus E$ with $A\setminus Z$, where $E=\operatorname{Exc}(\pi)$.

For $0\ne\xi\in\bigwedge^p T_xX$ decomposable, put
$\mathbf e_p=e_1\wedge\cdots\wedge e_p$. In the ball normalization
\cite[Definition~0.2.6]{Etesse},
\[
 e_{p,X}(x,\xi)=
 \left(\sup_h\left\{|\lambda|\ \middle|\
  (\textstyle\bigwedge^p\dd h_0)\mathbf e_p=\lambda\xi\right\}\right)^{-1},
\]
where $h\colon\B^p\to X$ is holomorphic with $h(0)=x$. Set $e_{p,X}(x,0)=0$.
Thus $e_{1,X}=k_X$. Using $\Delta^n$ in place of $\B^n$ for $p=n$
gives $\Psi_X$ \cite[Definition~1.1]{Voisin}.
For $402\le p\le n$, \eqref{eq:ball} gives
\[
    |\lambda|\,\big\|(\textstyle\bigwedge^p\dd\pi_x)\xi\big\|
       =\big\|{\textstyle\bigwedge^p}\dd(\pi\circ h)_0\big\|\le C.
\]
Taking the reciprocal of the supremum proves \eqref{eq:eisenman-lower}.
On compact subsets of $U$ this lower bound dominates a positive
multiple of any fixed Hermitian norm.

\begin{proof}[Proof of \cref{thm:volume}\cref{itm:volume}]
By \cref{thm:periodfamily,thm:main}, $X$ is Oka-1. Hence every tangent vector is the derivative of an entire curve \cite[\S1]{AF}. Dilation gives $k_X=0$, including along $E$.

Restricting maps from $\Delta^n$ to $\B^n$ gives $\Psi_X\ge e_{n,X}$. Since $\dd\pi_x$ is invertible on $U$, \eqref{eq:eisenman-lower} with $p=n$ gives the lower bound in \eqref{eq:vol}.

Yau's definition allows meromorphic maps that are holomorphic near the origin \cite[Definition~1.13]{Voisin}. For $x\in U$ choose $a\in V$ with $q(a)=\pi(x)$. The maps
\[
 h_R\colon\Delta^n\dashrightarrow X,\qquad
 h_R(z)=\pi^{-1}\big(q(a+Rz)\big)\qquad(R>0)
\]
are holomorphic near $0$ and send it to $x$. Their absolute Jacobians
there grow as $R^n$, proving $\widetilde\Psi_X=0$ on $U$.

As $E$ has measure zero, $X$ is measure hyperbolic \cite[Definition~1.9]{Voisin}. For the algebraic condition we apply Voisin's argument preceding \cite[Conjecture~2.21]{Voisin} to $A\dashrightarrow X$. We will use the resulting degree estimate again in part~\cref{itm:etesse}.

Fix an ample line bundle $L$ on $X$ and a very ample line bundle $H$ on $A$. Choose $b$ so that $bL-\pi^*H$ is globally generated. Fix a smooth complete intersection curve $C\subset A$ of genus at least two. For each positive integer $m$, the maps
\[
 f_{m,a}\colon C\to X,\qquad z\longmapsto\pi^{-1}(a+[m]z)
 \qquad(a\in A\setminus(Z-[m]C))
\]
form a covering family. Indeed $\dim(Z-[m]C)\le n-1$, and varying $a$ with $z$ fixed sweeps out an open subset of $U$. Since translations preserve numerical classes and $[m]^*H\equiv m^2 H$,
\[
       b\deg f_{m,a}^*L\ge m^2\deg(H|_C).
\]
Hence $\deg f_{m,a}^*L/(2g(C)-2)$ is unbounded, contrary to \cite[Lemma~2.19 and Definition~2.20]{Voisin}.
\end{proof}

\noindent\emph{Remark.} By \eqref{eq:vol}, Voisin's comparison conjecture \cite[Conjecture~2]{VoisinK} would give $\Phi_{X,\mathrm{an}}>0$ on $U$. Since $\kappa(X)=0$, Dedieu's vanishing conjecture \cite[Conjecture~4.1]{Dedieu} would give $\Phi_{X,0}=0$ on a dense Zariski open set. The identity $\Phi_{X,0}=\Phi_{X,\mathrm{an}}$ \cite[Proposition~2.6]{Dedieu} precludes both conjectures from holding on $X$.

For $s\in V_+$, dilation shows that $\Psi_{X_s}$ vanishes on the image of the regular locus of the lift of $G$. On Oka fibers, first-jet interpolation and dilation give vanishing everywhere.

\begin{proof}[Proof of \cref{thm:volume}\cref{itm:core}]
Specialness gives $\ess(X)=0$ \cite[\S3.2, p.~546]{Campana}, and
\eqref{eq:eisenman-lower} gives positivity over $U$. The projection
$f\colon Y=X\times S\to S$ has special fibers and no multiple fibers.
Its orbifold base is $S$ with zero boundary, hence of general type.
Thus $f$ is the core by \cite[Proposition~3.12]{Campana}.

Fix $s\in S$ and put $i_s(x)=(x,s)$. Holomorphic maps contract $e_p$ by postcomposition of test maps. Applying this to $i_s$ and its left inverse $\pr_X$ gives, for $x\in U$, $402\le p\le n$ and nonzero decomposable $\xi\in\bigwedge^p T_xX$,
\[
 e_{p,Y}\bigl((x,s),(\textstyle\bigwedge^p\dd i_s)_x\xi\bigr)
    =e_{p,X}(x,\xi)>0.
\]
For $p\le\dim S$ any pullback from $S$
vanishes on these vectors because $f\circ i_s$ is constant.
For $p>\dim S$ the same formula shows that $e_{p,Y}\not\equiv0$.

The Kobayashi pseudodistance vanishes along each fiber by
part~\cref{itm:volume}. Both $f$ and the section $s\mapsto(x,s)$
for fixed $x$ are distance decreasing. Hence the pseudodistance on
$Y$ is the pullback of that on $S$.
\end{proof}

Recall that $X$ is \emph{pseudo $p$-analytically hyperbolic} if $e_{p,X}$ dominates a continuous pseudometric on decomposable $p$-vectors that is positive on nonzero vectors outside a proper analytic subset \cite[Definition~0.2.7]{Etesse}. For $p$-analytic hyperbolicity the exceptional set must be empty. In top degree this is stronger than Voisin's positivity almost everywhere.

\begin{proof}[Proof of \cref{thm:volume}\cref{itm:etesse}]
We use the numbering in \cite[Conjecture~5]{Etesse}. The lower bound in \eqref{eq:eisenman-lower} proves (3).
Since $\kappa(X)=0$ and $k_X\equiv0$, conditions (1) and (2),
general type and pseudo hyperbolicity, both fail.

\smallhead{The exceptional divisor}
Condition (4) requires $n$-analytic hyperbolicity everywhere.
Take local coordinates $(u,v,y)$ centered at a point of $A$ on
just one center, given by $u=v=0$, with $y\in\C^{n-2}$. For a fixed
small $c>0$ the maps
\[
  \B^n\longrightarrow A,\qquad
  (s,t,z)\longmapsto (c\,e^{m(s-2)},ct,cz),\qquad m=1,2,\ldots,
\]
stay in the chart and miss the center. In blowup coordinates $(u,v/u,y)$ the images of the origin tend to $(0,0,0)$ on $E$, while the absolute Jacobians of the lifts at the origin equal $mc^{n-1}$. At these image points $e_{n,X}$ is at most $(mc^{n-1})^{-1}$ on the coordinate volume vector. Any continuous pseudometric below $e_{n,X}$ therefore vanishes on the limiting vector. This excludes (4) without requiring pointwise vanishing of $e_{n,X}$ on $E$.

\smallhead{Picard hyperbolicity}
Conditions (5)--(7) concern meromorphic extension from punctured polydiscs \cite[Definition~0.2.14]{Etesse}. We use a full-rank map with nontrivial monodromy in the universal cover of $A$. Extend $0\ne\lambda\in\Lambda$ to a complex basis $\lambda,v_2,\ldots,v_n$ of $V$. For $(s,w)\in\Delta^*\times\Delta^{n-1}$ put
\[
 F(s,w)=a+q\left(\frac{\lambda\log s}{2\pi\ii}
                   +\delta s\sum_{j=2}^n w_jv_j\right).
\]
A change of logarithm adds a lattice vector. The differential is
invertible for every $\delta>0$, since its first column has
$\lambda$-coefficient $1/(2\pi\ii s)$ and the others are $\delta s v_j$.

We choose $\delta>0$ and $a\in A$ so that $F$ misses $Z$. If $F$ meets $Z$ on the annulus $k\le-\log|s|\le k+1$ for an integer $k\ge0$, then $a$ lies within $C_1\delta e^{-k}$ of
\[
 S_k=\left\{z-q\left(\frac{\lambda(-t+\ii\theta)}{2\pi\ii}\right)
     \ \middle|\ z\in Z,\ k\le t\le k+1,\ 0\le\theta\le2\pi\right\}.
\]
All $S_k$ are translates of $S_0$. Each center has real
dimension $2n-4$, so $S_0$ is covered by finitely many Lipschitz
images of compact sets in $\R^{2n-2}$. Covering these sets by
$O(r^{-(2n-2)})$ balls of radius $r$ gives an $O(r^2)$ bound for the
Haar measure of the $r$-neighborhood of $S_k$, uniformly in $k$.
For normalized Haar measure the total is at most
$C_2\delta^2\sum_{k\ge0}e^{-2k}<1$ for $\delta$ sufficiently small.

The lift $\pi^{-1}\circ F$ has open image. A meromorphic extension would project to a holomorphic map near a general point of $s=0$, since the indeterminacy locus has codimension at least two. But for every fixed $w$ a circle around $s=0$ maps to the nonzero class $\lambda\in\pi_1(A)$. This excludes (7).

Choose a source point mapping outside any prescribed proper exceptional set. Fix all but $p-1$ of the $w$-coordinates at their values there. The restriction has rank $p$ and the same monodromy, excluding (6). Fixing all $w$ excludes (5), with the convention for $p=1$ following \cite[Definition~0.2.14]{Etesse}.

\smallhead{Algebraic hyperbolicity}
Keep $L,H,b$ from part~\cref{itm:volume}. The same curves exclude (8), since for every $m$ a general translate lifts to a curve meeting the complement of any fixed proper closed subset of $X$. Conditions (9) and (10), with $d=p$ and $d=n$ respectively, require a uniform upper bound \cite[Definition~0.3.4]{Etesse} on
\[
                 \frac{f^*L\cdot K_W^{d-1}}{K_W^d}
\]
for rational maps $f\colon W\dashrightarrow X$ of rank $d$ from
smooth projective $d$-folds with $K_W$ ample. In (9) one may exclude
maps with image contained in a fixed proper closed subset of $X$.

For $d<n$ let $g\colon W\to A$ be the inclusion of a smooth complete intersection of $n-d$ members of $|H|$. For $d=n$ take the double cover branched over a smooth member of $|2H|$. Then $K_W=(n-d)H|_W$ by adjunction in the first case and $K_W=g^*H$ in the second. Both are ample.

Fix a proper closed subset $\Sigma\subset X$ and $w_0\in W$. For each integer $m>0$ choose $a\in A$ with $a+[m]g(w_0)\in\pi(U\setminus\Sigma)$. The rational map
\[
        f_{m,a}\colon W\dashrightarrow X,\qquad
        w\longmapsto\pi^{-1}\big(a+[m]g(w)\big)
\]
has generic rank $d$ and meets $X\setminus\Sigma$.
We have
\[
          b\, f_{m,a}^*L\cdot K_W^{d-1}
           \ge m^2 g^*H\cdot K_W^{d-1}.
\]
Indeed, pull back a section of $bL-\pi^*H$ nonzero at a general image point. Since $W$ is smooth, the line bundle and section extend across the indeterminacy locus of codimension at least two. Intersecting the resulting effective divisor with $K_W^{d-1}$ gives the inequality. As $g^*H$ is ample, the ratio is unbounded even for this fixed $W$.
\end{proof}

\Needspace{8\baselineskip}
\section{Dominability and the real subfield}\label{sec:family}

We first answer Lu's question \cite[\S6, p.~30]{Lu}. Every fiber in \cref{thm:periodfamily,thm:main} is Oka-1. Interpolation on a discrete subset of $\C$ gives a dense entire curve \cite[\S1]{AF}, and interpolation at two points gives vanishing Kobayashi pseudodistance.

Now suppose $\pi\colon X\to A$ satisfies \eqref{eq:ball}. Let $F\colon\C^m\to X$ be holomorphic with image meeting $X\setminus E$, where $E=\operatorname{Exc}(\pi)$. At $a\in\C^m$ apply \eqref{eq:cylinder} to $(z,w)\mapsto F(a+L(z,w))$ on $\Delta^{401}\times\C$ for every linear map $L\colon\C^{402}\to\C^m$. This gives $\rk\dd(\pi\circ F)_a\le401$. Since $\pi$ is locally biholomorphic off $E$, we have $\rk\dd F\le401$ on the dense open set $F^{-1}(X\setminus E)$ and hence everywhere.

By Sard's theorem the image of $F$ has measure zero in $X$. The same holds if the image lies in $E$. In particular, no such image contains a dense open subset of $X$ as required in \cite[\S3.4(C)]{Gromov}. Composing the universal covering of $A$ with $\pi^{-1}$ gives a meromorphic map $\C^n\dashrightarrow X$ of full generic rank.

For the rest of this section we use the family of \cref{thm:main}, for which
\[
       \Dom(X_t)=0\quad(t\in V_-),\qquad \Dom(X_t)=1\quad(t\in V_+).
\]
The cardinalities of $V_\pm$ suffice to find conjugate fibers. For a prescribed automorphism we need more. A rational function with its only pole in $V_-$ maps the dominable parameters to a bounded set with nonempty interior. This set will also recover $\R$.

\subsection{Conjugation and algebraic descriptions of dominability}\label{sec:bounded}

\begin{proof}[Proof of \cref{thm:symmetry}\cref{itm:conjugates}]
Adjoin to $k$ the finitely many coefficients defining the curve, the family, $A$ and the morphisms. Let $K$ be the algebraic closure of this field in $\C$, so $|K|\le\max(\aleph_0,|k|)<\cont$. Write $T_K$ for the model of $T$ over $K$. Since $|V_\pm|=\cont$ and $|E\cup T_K(K)|<\cont$, we can choose
\[
           t_\pm\in V_\pm\setminus\big(E\cup T_K(K)\big).
\]
Both points map to the generic point of $T_K$, since every closed point is $K$-rational. They give two $K$-embeddings of $K(T_K)$ into $\C$. Each image has cardinality less than $\cont$, so $\C$ has transcendence degree $\cont$ over it. Matching transcendence bases and passing to algebraic closures gives $\sigma\in\Aut(\C/K)$ with $\sigma(t_+)=t_-$. The family descends to $K$, hence $X_{t_+}^\sigma\simeq_\C X_{t_-}$.
\end{proof}

The projection $X_{t_+}^\sigma\to X_{t_+}$ is a base change of the $k$-automorphism of $\operatorname{Spec}\C$ induced by $\sigma$. Thus the two fibers are isomorphic over $k$. Their dominability distinguishes them over $\C$, although both are birational to $A$.
They are diffeomorphic by Ehresmann's theorem, since the family is a proper submersion over the connected Riemann surface $T(\C)$.

We can prescribe fewer than $\cont$ auxiliary varieties, morphisms and coefficients in advance. Each finite type datum uses only finitely many coefficients, so together they generate a field of size less than $\cont$. No constructibility assumption is needed.

We turn to \cref{thm:symmetry}\cref{itm:symmetry}. We construct a bounded set $B\subset\C$ from the dominable fibers. If $\sigma$ preserves dominability on the family, then $\sigma(B)$ is measurable even without any regularity assumption on $\sigma$.

Choose a relative projective embedding $\mathcal X\hookrightarrow\PP^m_T$. Flatness and connectedness give a single Hilbert polynomial $P$. Write $\eta\colon T\to H$ for the
classifying map to the locus $H\subset\Hilb^P(\PP^m)$ of smooth geometrically connected $n$-folds. This locus is open and defined over $\Q$. Indeed, smoothness of the fibers is open by flatness and properness, and there the number of geometric connected components is locally constant \cite[Tag 0E0N]{Stacks}. Set
\[
                 \Dloc_H=\{h\in H(\C):\Dom(X_h)=1\},
\]
where $X_h$ is the Hilbert fiber.

\Needspace{7\baselineskip}
\begin{lemma}\label{lem:measurable}
If $R\subset\A^1_\C\times H_\C$ is constructible, then the set
\[
          B_R=\{z\in\C:\exists h\in\Dloc_H,\ (z,h)\in R\}
\]
is Lebesgue measurable. If $B_R+\Q(\ii)=\C$, then $B_R-B_R$ contains a neighborhood of zero.
\end{lemma}

\begin{proof}
The spaces $H(\C)$ and $\Hol(\C^n,\PP^m)$ are Polish in the Euclidean and compact-open topologies, respectively. The latter is closed in the space of continuous maps. To test $F(\C^n)\subset X_h$, it suffices to check a countable dense subset of $\C^n$ against the universal family. This is a closed condition on $(h,F)$. Rank $n$ at zero is open by Cauchy's estimates, and a translation moves any regular point to zero. Thus $B_R$ is the projection of a Borel subset of $\C\times H(\C)\times\Hol(\C^n,\PP^m)$, hence Lebesgue measurable \cite[Theorem~4.25]{Marker}.

If countably many translates cover $\C$, then $B_R$ has positive measure. Take $E\subset B_R$ of finite positive measure. Continuity of translations in $L^1$ gives $|E\cap(E+t)|>0$ for all small $t$, so $E-E\subset B_R-B_R$ contains a neighborhood of zero.
\end{proof}

Choose $p_-\in V_-$. By Riemann--Roch there is a nonconstant rational function $f$ on the smooth completion $\overline T$ with only one pole, at $p_-$, since $\ell(rp_-)\ge2$ for $r>g(\overline T)$. Set $T'=T\setminus\{p_-\}$ and
\begin{equation}\label{eq:bounded}
   B=\{f(t):t\in T'(\C),\ \Dom(X_t)=1\}.
\end{equation}
The dominable parameters stay away from the pole, so compactness of $\overline T$ bounds $B$. The open set $f(V_+)\subset B$ is nonempty, hence $B+\Q(\ii)=\C$. By Chevalley's theorem the image $R_0=(f,\eta)(T')$ is constructible. Taking the image of all of $T'$ here gives $B=B_{R_0}$.

\begin{proof}[Proof of \cref{thm:symmetry}\cref{itm:symmetry}]
Suppose that $\Dom(X_t^\sigma)=\Dom(X_t)$ for every $t\in T(\C)$. Applying $\sigma$ to the two coordinates of $R_0$ gives the constructible relation $R_0^\sigma$ of the conjugate family. Since $H$ is defined over $\Q$, our assumption gives
\[
           \sigma(B)=B_{R_0^\sigma}.
\]
Since $\sigma$ preserves $\Q(\ii)$, the $\Q(\ii)$-translates of $\sigma(B)$ cover $\C$. By \cref{lem:measurable}, $\sigma(B)$ is measurable and $\sigma(B-B)$ contains a neighborhood of zero. On this neighborhood $\sigma^{-1}$ is bounded because $B-B$ is bounded. Additivity and division by arbitrarily large integers give continuity at zero. Thus $\sigma^{-1}$ fixes $\R$ by density of $\Q$, leaving only the two choices for the image of $\ii$. Conversely, conjugation preserves full rank by sending $F$ to $z\mapsto\overline{F(\bar z)}$ in conjugate coordinates.

For transport over a subfield $k$, we use
\begin{equation}\label{eq:fixedfield}
 \Aut(\C/k)\subseteq\{\id,\kappa_{\C}\}\quad\Longleftrightarrow\quad \R\subseteq k\quad\Longleftrightarrow\quad k=\R\ \text{or}\ k=\C .
\end{equation}
Indeed, $\C^{\Aut(\C/k)}=k$. To move a transcendental element, include it in a transcendence basis and add $1$ to it. To move an algebraic element outside $k$, send it to a distinct conjugate and fix a transcendence basis. Both maps extend to algebraic
closures. Thus the first inclusion in \eqref{eq:fixedfield} forces $\R\subseteq k$. The rest follows from $[\C:\R]=2$.
\end{proof}

More generally, a criterion invariant under isomorphisms and simultaneous transport of the input and a marked diagram $\mathcal P$ cannot characterize dominability if $\mathcal P^\sigma\simeq\mathcal P$ as marked diagrams for some discontinuous $\sigma\in\Aut(\C)$.

We now apply \cref{thm:symmetry} to two ways of describing the dominable locus $\Dloc_H$. A constructible test records membership in a Zariski-constructible subset of $H$. We allow an arbitrary rule for combining the answers. Alternatively, on each chart of a fixed finite affine cover over $\Q$, we allow a system of polynomial equations over a subfield $k\subseteq\C$ in the coordinates of $h$ and auxiliary variables. Both the system and the set of variables may be infinite. We accept $h$ if the system has a simultaneous complex solution.

\begin{corollary}[Algebraic descriptions of the dominable locus]\label{cor:hilbert}
Let $n\ge1000$ and let $H\subset\Hilb^P(\PP^m)$ be the open locus of smooth geometrically connected $n$-folds for the embedding chosen above.
\begin{resultparts}
\item\label{itm:tests} The least cardinality of a family $(E_j)_{j\in J}$ of constructible tests for which some function $\Phi\colon\{0,1\}^J\to\{0,1\}$ satisfies
\[
    \Dom(X_h)=\Phi\big((\mathbf 1_{E_j}(h))_{j\in J}\big)
    \qquad(h\in H(\C))
\]
is $\cont$.
\item\label{itm:systems} Polynomial systems as above describe $\Dloc_H$ if and only if $\R\subseteq k$. In that case the least total number of equations across the charts is $\cont$. The upper bound holds over $\R$ for every fixed Hilbert presentation over $\Q$.
\end{resultparts}
\end{corollary}
\begin{proof}
For \cref{itm:tests}, pull each $E_j$ back along $\eta\colon T\to H$. Each pullback is finite or cofinite since $T$ is an irreducible curve. If $|J|<\cont$, the union of the finite exceptional sets has size at most $\max(\aleph_0,|J|)<\cont$. Outside this union all tests are constant, yet both $V_+$ and $V_-$ still have points. Conversely, testing all closed points suffices and $|H(\C)|\le\cont$.

For \cref{itm:systems}, let $k_0$ be the field generated over $\Q$ by the coefficients of systems describing $\Dloc_H$. Each $\sigma\in\Aut(\C/k_0)$ preserves $\Dloc_H$ by transporting solutions in both directions. Since the charts and universal family descend to $\Q$, the fiber at $\sigma(\eta(t))$ is isomorphic to $X_t^\sigma$. Hence $\Dom(X_t^\sigma)=\Dom(X_t)$ for all $t$. By \cref{thm:symmetry}\cref{itm:symmetry} and \eqref{eq:fixedfield}, $\R\subseteq k_0\subseteq k$. With $\lambda<\cont$ equations we would have $|k_0|\le\max(\aleph_0,\lambda)<\cont$, a contradiction.

Conversely, suppose $\R\subseteq k$. On each chart, embedded over $\Q$ in $\A^m$ with $m\ge1$, the complement of $\Dloc_H$ is a union of complex conjugation orbits, since conjugating a dominating map preserves its rank. For each excluded orbit $O=\{a,\bar a\}$, possibly a singleton, write
\[
(h_i-a_i)(h_j-\bar a_j)=U_{ij}(h)+\ii V_{ij}(h),\qquad U_{ij},V_{ij}\in\R[h_1,\ldots,h_m].
\]
These real polynomials cut out $O$. Each product and its coefficientwise conjugate vanish on $O$, while for $h\notin O$ some $h_i-a_i$ and some $h_j-\bar a_j$ are both nonzero.
List the polynomials as $f_{O,1},\ldots,f_{O,r_O}$. For each excluded orbit impose the equation
\[
                  \sum_{\ell=1}^{r_O} u_{O,\ell} f_{O,\ell}(h)=1 .
\]
It is solvable exactly when $h\notin O$. Since the variables for different orbits are disjoint, simultaneous solvability is equivalent to $h\in\Dloc_H$. There are at most $\cont$ orbits across the finitely many charts.
\end{proof}

Each set in the $\sigma$-algebra generated by constructible sets depends on only countably many tests. Part~\cref{itm:tests} therefore puts $\Dloc_H$ outside this $\sigma$-algebra. Euclidean Borel measurability remains open. The upper bound in \cref{itm:systems} uses only conjugation invariance and gives no way to find the excluded orbits.

\subsection{Recovering the real subfield}\label{sec:recover}

To prove \cref{itm:fixed-dim}~$\Rightarrow$~\cref{itm:real} in \cref{thm:classification}, we recover $\R$ from the single locus $\Dloc_H$. We first identify the affine line and $\Q$ inside $\VV$.

A point is an arrow from a terminal object. Universal properties specify the products and equalizers below. Write $\mathbf K=(K,+,\cdot,0,1)$ for a ring object with its structure maps and product diagrams, and $\FF$ for the affine line with its usual ring structure. The ring structure matters because translations of the line can move its real locus.

\begin{lemma}\label{lem:field}
A connected commutative unital ring object $K$ in $\VV$ whose points form a field with $0\ne1$ is uniquely isomorphic to $\FF$ as a ring object. On its points one can define, without parameters, the relation
\[
  \mathsf{Pow}(d,x,y)\quad\defeqv\quad d\in\NN,\quad y=x^d,\qquad \NN=\{0,1,2,\ldots\},\quad x^0=1.
\]
\end{lemma}

\begin{proof}
Connectedness is expressed by requiring every arrow to the coproduct of two terminal objects to be constant. The additive group is smooth, since it is reduced and translations carry a smooth point to every closed point. Its connectedness implies irreducibility, and its dimension is positive. Write $L_a$ for multiplication by $a$. Then $a\mapsto\dd_0L_a$ is a regular map to $\operatorname{End}_\C(T_0K)$, obtained by differentiating the multiplication morphism in the second variable along the zero section. It respects addition by distributivity and multiplication by the chain rule. Its determinant vanishes exactly at $0$, since $L_a$ is an isomorphism for every nonzero point $a$. The principal ideal theorem gives $\dim K=1$.

Thus $\dd_0L_a$ is a scalar, and the scalar map $K\to\A^1$ is a unital ring map injective on points. Its image is an infinite constructible additive subgroup of $\C$, hence is all of $\C$. This bijective morphism of smooth curves is an isomorphism. Indeed, it is generically of degree one in characteristic zero, and a birational quasi-finite morphism to a normal curve is an open immersion. A polynomial automorphism of $\A^1$ fixing $0,1$ is the identity.

For $\mathsf{Pow}$, ask for regular maps $f,g\colon\FF\to\FF$ such that
\[
 f(1)=1,\qquad f(st)=f(s)f(t),\qquad f(x)=y,\qquad f(T)-1-d(T-1)=(T-1)^2g(T).
\]
Comparing coefficients in two variables gives $f(T)=T^k$ with $k\in\NN$, and the last equation gives $d=k$. This defines $\NN$, its usual order by addition, $\Z=\NN-\NN$, and the fractions $\Q$.
\end{proof}

Using this copy of $\Q$, present $H(\C)$ from \cref{sec:bounded} by finitely many affine charts over $\Q$, each with a predicate for $\Dloc_H$. Integers label the charts, and the overlap maps are definable over $\Q$.

\Needspace{7\baselineskip}
\begin{proposition}\label{prop:real}
For the Hilbert locus in \cref{cor:hilbert}, the usual $\R$ is definable without parameters in the field $\C$ expanded by the predicates $\Q$ and $\Dloc_H$.
\end{proposition}
\begin{proof}
We have to remove the coefficients of the curve and the function used to obtain \eqref{eq:bounded}. On the chosen charts replace all coefficients in a finite Boolean description of the constructible relation $R_0$ of \cref{sec:bounded} by a variable tuple $a$. Keep the chart conditions fixed. Denote the resulting formula by $R(a,z,h)$. Set
\[
 B_a=\{z:\exists h\in\Dloc_H\ R(a,z,h)\},\qquad P(a)\ \defeqv\ \forall w\in\C\ \exists r\in\Q(\ii)\quad w-r\in B_a .
\]
Either square root of $-1$ gives the same $\Q(\ii)$. There exists $a_0$ with $B_{a_0}=B$. No assumption about the other specializations of the equations is necessary.

For every $a$, \cref{lem:measurable} applies to the specialized constructible relation. We claim
\begin{equation}\label{eq:recover}
 z\in\R\quad\defeqv\quad\forall a\ \bigl(P(a)\ \Longrightarrow\ \forall b\in\Q^\times\ \exists q\in\Q\quad b(z-q)\in B_a-B_a\bigr).
\end{equation}
If $P(a)$ holds, then $B_a-B_a$ contains a neighborhood of zero. For real $z$ and any $b$, take a rational $q$ sufficiently close to $z$. Conversely, $P(a_0)$ holds by density of $\Q(\ii)$. If $B-B$ is bounded by $M$, taking $a=a_0$ and $b=1,2,\ldots$ forces
$|\operatorname{Im}z|\le M/b$ for every such $b$. The formula uses no complex parameters.
\end{proof}

To apply \cref{prop:real}, we show how an object formula detecting dominability on the fibers of $H$ defines $\Dloc_H$ on each chart. The universal family on such a chart has homogeneous equations with regular coefficients over $\Q$. At $h\in H(\C)$ take their common zero locus in $\A^{m+1}\setminus\{0\}$ by an equalizer. The complement of the origin is universal for maps with empty fiber over zero.

The punctured cone is the tautological line bundle over $X_h$ with its zero section removed. Its projection is the coequalizer of the $\GG_m$-action and the first projection to the cone. Indeed, the map to $X_h$ has local sections, and points in a fiber differ by a scalar. Only finitely many fixed coordinates and equations occur. Thus the object formula defines $\Dloc_H$ in $\mathcal M$ on each chart. By \eqref{eq:recover} and \cref{lem:field} it defines $\RR(\mathbf K,x)$ on every copy of $\FF$ with the same parameters.

\subsection{Uniform definability of dominability}

For \cref{itm:real}~$\Rightarrow$~\cref{itm:all-dim} in \cref{thm:classification} we need one formula for sequences of polynomial maps in all dimensions and degrees. Work in $\VV$ with $\RR$ added, and take $0\in\NN$ as in \cref{lem:field}.

For $d\in\NN_{>0}$, a coordinate presentation of length $d$ consists of an object $V$ and a morphism $e\colon V\times\FF\to\FF$ with the following property. For every object $T$ and arrow $g\colon T\times\FF\to\FF$ there is a unique $a\colon T\to V$ such that
\begin{equation}\label{eq:coord}
 \forall i\in\NN,\ i<d\quad e(a(-),i)=g(-,i)\quad\text{as arrows }T\to\FF .
\end{equation}
Only one index is quantified, independently of $d$. Interpolation at $0,\ldots,d-1$ realizes any $d$ regular functions on $T$ as $g(-,0),\ldots,g(-,d-1)$. Thus \eqref{eq:coord} is the product property of $\FF^d$. Conversely, interpolation supplies $e$ on the product.

Write $v_i=e(v,i)$ for $0\le i<d$. With $\RR$ available we can express $\|v-w\|_\infty<r$ for $r\in\R_{>0}$ by requiring $x^2+y^2<r^2$ for each coordinate difference $x+\ii y$, with $x,y$ real. Squares define the real order, and either square root of $-1$ works. The same applies to weak inequalities.

\Needspace{7\baselineskip}
\begin{lemma}\label{lem:code}
Fix $\ii^2=-1$. For $V,W$ in coordinate presentations of arbitrary positive lengths $d,m$, there is a uniform formula $\Fit_{\ii}(s,j,P)$ with $s$ a fixed finite tuple of real points, $j\in\NN$ and $P\colon V\to W$ an arrow. For each $s,j$ at most one arrow fits. Every sequence of polynomial maps $V\to W$ has such a code, with one fitting arrow for each $j$.
\end{lemma}

\begin{proof}
A polynomial map is determined by its values on $\NN^d$. We encode the inputs by pairs of integers and the values by two real numbers. We suppress $\ii$ in the notation.

First, for $a,b\in\NN$ write $v(a,b)$ for the point of $V$ with
\[
       v(a,b)_i=\operatorname{rem}(a,1+(i+1)b),\qquad 0\le i<d .
\]
Division with remainder in $\NN$ defines $v(a,b)$ using one coordinate index. To obtain any tuple in $\NN^d$, choose $b$ divisible by $d!$ and larger than all its entries. Any common divisor of two moduli is prime to $b$ and divides the difference of their indices, hence equals one. The Chinese remainder theorem supplies $a$. The factorial enters only in this proof of surjectivity.

Second, any real array indexed by a fixed finite power of $\NN$ has a single real code. For each index $\nu$ and rational $p/q$ with $p\in\Z$, $q>0$ integral, record whether $p/q$ is less than the array entry. Encode the sign of $p$ by $2p$ for $p\ge0$ and $-2p-1$ for $p<0$, and use a fixed iteration of the pairing polynomial $(l,r)\mapsto(l+r)(l+r+1)/2+r$ on the resulting tuple. For bits $\eta_k\in\{0,1\}$, put
\[
s=\sum_{k=0}^\infty\eta_k3^{-k-1},\qquad\eta_k=\lfloor3^{k+1}s\rfloor-3\lfloor3^ks\rfloor .
\]
The tail is at most $1/2$ after removing the integer part. The sum proves existence, and the digit formula is definable by \cref{lem:field} and the real order. The bits determine each entry uniquely by its rational lower cut.

Use two such codes for the real and imaginary parts of $P_j(v(a,b))_i$ at indices $(j,a,b,i)$ with $i<m$. Ask that $P(v(a,b))_i$ have these cuts for every $a,b,i$. This defines $\Fit(s,j,P)$. Uniqueness follows from Zariski density of $\NN^d$ by successive univariate interpolation. Requiring a fitting arrow for every $j$ excludes invalid codes.
\end{proof}

\begin{proof}[Proof of \cref{thm:classification}]
Assume \cref{itm:real}. We use $\RR$ to express the existence of an entire map whose image contains a nonempty open subset of $X$.

Choose three coordinate presentations $V,W,E$ of positive lengths, an arrow $L\colon W\to E$, and the equalizer $Z$ of $L$ and zero on $W^\times=W\setminus\{0\}$. Denote the inclusion by $\iota$. Thus $Z$ is a reduced locally closed subvariety of $W$. Require it to be nonempty and irreducible. The latter requirement has a single test
\[
 \begin{split}
 &\forall f,g\colon W\to\FF,\qquad
 \big(\forall z\in Z(\C)\quad f(\iota z)g(\iota z)=0\big)\\
 &\hspace{32mm}\Longrightarrow\
 \big(f\circ\iota=0\ \text{or}\ g\circ\iota=0\big).
 \end{split}
\]
This says that the vanishing ideal of the closure of $Z$ in $W$ is prime. Since $Z$ is open in its closure, this is equivalent to irreducibility. Also require a morphism $p\colon Z\to X$ surjective on complex points.

Choose a single root $\ii^2=-1$ for all addresses and a code $s$ as in \cref{lem:code}. Require $\forall j\in\NN\ \exists P\colon V\to W$ with $\Fit_\ii(s,j,P)$, and impose
\begin{equation}\label{eq:cauchycode}
 \begin{aligned}
 &\forall R,\delta\in\R_{>0}\ \exists J\in\NN\
     \forall j,k\in\NN_{\ge J}\ \forall v\in V(\C),\\
 &\qquad \|v\|_\infty\le R\quad\Longrightarrow\quad
                \|P_j(v)-P_k(v)\|_\infty<\delta .
 \end{aligned}
\end{equation}
Here and below a displayed arrow $P_j$ abbreviates universal quantification over arrows subject to $\Fit(s,j,P_j)$. Write $\operatorname{Val}(v,w)$ for
\[
 \forall\delta\in\R_{>0}\ \exists J\in\NN\
 \forall j\in\NN_{\ge J}\qquad \|P_j(v)-w\|_\infty<\delta .
\]
The remaining requirements are
\begin{align}
 &\forall v\in V(\C)\ \exists y\in Z(\C)\quad
              \operatorname{Val}(v,\iota y), \label{eq:val}\\
 &\exists z_0\in Z(\C)\ \exists r\in\R_{>0}\ \forall z\in Z(\C)
 \quad \|\iota z-\iota z_0\|_\infty<r \notag\\
 &\hspace{14mm}\Longrightarrow\
 \exists v\in V(\C)\ \exists y\in Z(\C)\quad
          \operatorname{Val}(v,\iota y)\ \land\ p(y)=p(z).
 \label{eq:interior}
\end{align}
All initial choices are existential and all tuples have fixed length. Given $\RR$, the formula quantifies only over objects, arrows and points.

\smallhead{From the formula to a dominating map}
By \eqref{eq:cauchycode} the polynomial maps converge locally uniformly. Their holomorphic limit factors through $Z$ by \eqref{eq:val}, giving $G\colon V(\C)\to Z(\C)$. By \eqref{eq:interior}, $pG$ covers $p(U)$ for some nonempty Euclidean open set $U\subset Z(\C)$.

Since $p$ is dominant, generic smoothness gives a dense Zariski open set on which $Z$ is smooth and $p$ is a submersion. This set meets $U$ because $Z$ is irreducible. Thus $p(U)$ contains an open subset of $X(\C)$. By Sard's theorem $pG$ has rank $n=\dim X$ somewhere. Restrict to a suitable affine $n$-plane through that point.

\smallhead{From a dominating map to the formula}
Conversely, let $X\subset\PP^{m-1}$ admit a dominating map from $\C^n$. Take $Z$ to be the punctured affine cone and $p$ its projection. Finite generation of the homogeneous ideal gives the required equalizer. The pullback of $\OO(-1)$ to $\C^n$ is holomorphically trivial by the exponential sequence and Cartan's theorem B, since $\C^n$ is Stein and contractible \cite[Corollary~2.2]{Chen}. A nowhere vanishing section gives an entire lift $G\colon\C^n\to Z$.

The Taylor polynomials of $\iota G$ converge uniformly on compact polydiscs and admit a code by \cref{lem:code}. By the inverse function theorem $pG$ covers a nonempty open set, so \eqref{eq:interior} holds over its preimage. For $n=0$ use a constant map with one-dimensional source. This proves \cref{itm:real}~$\Rightarrow$~\cref{itm:all-dim}.

Restriction gives \cref{itm:all-dim}~$\Rightarrow$~\cref{itm:fixed-dim}. For
\cref{itm:fixed-dim}~$\Rightarrow$~\cref{itm:real}, the construction in \cref{sec:recover} defines $\Dloc_H$ from the object formula. Now \cref{lem:field,prop:real} give $\RR$ without additional parameters.
\end{proof}

In the pure category $\VV$, the finitely many parameters of a formula form a diagram that descends to a finitely generated field $k$ by taking presentations and gluing data. For $\sigma\in\Aut(\C/k)$ identify each transported object with its representative in the skeleton, using the descents on the marked objects. Conjugating the transported arrows by these isomorphisms gives a category automorphism
fixing the diagram. Thus every formula with these parameters respects transport over $k$. By \cref{thm:symmetry}\cref{itm:symmetry} none defines dominability. Even if every scalar has a name, a formula uses only finitely many names.

A geometric characterization using the chosen complex realization remains open. For $\R\not\subseteq k$, \cref{thm:symmetry}\cref{itm:symmetry} excludes a criterion valid in all dimensions and invariant under transport over $k$. It gives no obstruction in fixed dimension below $1000$ or for varieties defined over $\overline{\Q}$.

\Needspace{25\baselineskip}
\appendix
\makeatletter
\def\@seccntformat#1{\ifcsname sectionprefix@#1\endcsname
  \csname sectionprefix@#1\endcsname\fi\csname the#1\endcsname\quad}
\def\sectionprefix@section{\appendixname\space}
\makeatother
\section{Conjugate varieties in distinct birational classes}
\label[appendix]{sec:conjugate}

The conjugate fibers in \cref{thm:symmetry}\cref{itm:conjugates} are birational to the same abelian variety. Using the full-measure statement in \cref{thm:periodfamily}, we now construct a pair in distinct birational classes. In one class every smooth projective model is dominable.

For $V/F$ and an embedding $\iota\colon F\hookrightarrow\C$ put $V_\iota=V\times_{F,\iota}\C$.

\begin{theorem}\label{thm:conjugate}
For every $n\ge1000$ there exist a finitely generated field $F/\Q$, a principally polarized abelian $n$-fold $A_0/F$ and a projective birational morphism $\pi_0\colon V\to A_0$ over $F$, with $V$ smooth and geometrically connected, having the following property.

For every $S\subset\C$ with $|S|<\cont$ there are an embedding $\iota\colon F\hookrightarrow\C$, an algebraically closed subfield $K\subset\C$ containing $S$, an element $t\in K(\iota(F))$ transcendental over $K$ and an automorphism $\sigma\in\Aut(\C/K)$ such that
\[
    \C=\overline{K(t)},\qquad \sigma(t)=t+1.
\]
The map $\pi\colon X=V_\iota\to A=(A_0)_\iota$ satisfies the Jacobian bound and the rank assertion of part~\cref{itm:main-rank} of \cref{thm:main}. The variety $X$ is special with $\kappa(X)=0$, and
\[
 X\ \text{is not dominable},\qquad X^\sigma=V_{\sigma\circ\iota}\ \text{is dominable}.
\]
A dominating map to $X^\sigma$ can be chosen with image in the isomorphism locus of $\pi^\sigma$. Moreover, every smooth projective variety birational to $A^\sigma$ over $\C$ is dominable.
\end{theorem}

The model is fixed before we choose $S$. Both embeddings of $F$ factor through the function field of a geometrically integral $K$-curve (\cref{sec:transport}). Here the curve may depend on the embeddings, whereas the curve of \cref{thm:main} is fixed.

\subsection{Two choices of periods and the avoidance property}
\label{sec:periods}

Fix $n\ge1000$ and $S\subset\C$ with $|S|<\cont$. The algebraic closure $k$ of $\Q(S)$ in $\C$ satisfies $|k|\le\max(\aleph_0,|S|)<\cont$. To obtain a point generic over $k$ we may have to avoid uncountably many analytic sets.

\begin{lemma}\label{lem:analytic-avoidance}
Let $U$ be an open box in $\R^r$ and $E\subset U$ a measurable set of positive measure. Given fewer than $\cont$ nonzero real analytic functions on $U$, there is a point of $E$ at which none vanishes.
\end{lemma}
\begin{proof}
For $r=1$ each zero set is countable. Their union has cardinality less than $\cont$, whereas $|E|=\cont$. For $r>1$ write the variables as $(s,w)$ with $s$ real. For each $g$ choose $w_g$ with $g(\cdot,w_g)\not\equiv0$. The parameters $s$ for which $g(s,\cdot)\equiv0$ lie in the countable zero set of $g(\cdot,w_g)$.

By Fubini, a positive-measure set of $s$ gives measurable slices $E_s$ of positive measure. The one-dimensional argument lets us choose such an $s$ outside all the exceptional sets. Apply induction to $E_s$.
\end{proof}

Write $\Ag_n$ for the coarse moduli space over $\Q$ of principally polarized abelian varieties of dimension $n$. Its complex uniformization is
\[
 p\colon\HH_n\longrightarrow\Sp(2n,\Z)\backslash\HH_n=\Ag_n(\C),\qquad
 \HH_n=\{\tau\in\Sym_n(\C):\operatorname{Im}\tau>0\}.
\]
The point $p(\tau)$ corresponds to the torus $B_\tau=A_\tau$ of \cref{sec:deform} with its standard principal polarization \cite[\S2]{HT}, \cite[\S\S6, 14]{Milne}. The uniformization gives geometric irreducibility of $\Ag_n$.
Fix a nonempty affine open $M\subset\Ag_n$ over $\Q$. For $a\in M(\C)$ and $\ell\subset\C$ a subfield, let $\ell(a)$ be the field generated over $\ell$ by the coordinates of $a$. The point is \emph{generic over $\ell$} if evaluation at $a$ is
injective on $\ell[M]$.

Let $|\ell|<\cont$ and suppose a connected complex submanifold of $\HH_n$ has Zariski-dense image under $p$. On a coordinate box mapping into $M$, consider the fewer than $\cont$ real analytic functions $|f\circ p|^2$ for $0\ne f\in\ell[M]$. None vanishes identically, by analytic continuation and Zariski density. By \cref{lem:analytic-avoidance}, every measurable subset of positive measure in the box contains a point whose image is generic over $\ell$.

First take the ball $B$ of \cref{thm:periodfamily}. Its image is Zariski dense since $p$ is open and $\Ag_{n,\C}$ is irreducible. In a box in $B$ mapping into $M$, almost every period satisfies \eqref{eq:dioph} in a unitary frame and the Jacobian bound for $\rho_\tau$ (\cref{sec:deform}). Choose one with $a=p(\tau)$ generic over $k$. Write $A=A_\tau$, $\pi=\rho_\tau\colon X=Y_\tau\to A$ and let $Z_-$ be the union of the centers.

For the second choice consider the convex domain
\[
 \mathcal L=\{D+\lambda\one\one^T\in\HH_n:D\text{ complex diagonal},\ \lambda\in\C\},
 \qquad \one=(1,\ldots,1)^T .
\]
For $\tau=D+\lambda\one\one^T$ let $q_\tau\colon\C^n\to B_\tau$ be the quotient map. The columns $v_j=(\operatorname{Im}\tau)e_j$ form a complex basis of $\C^n$. Each complex line $\C v_j$ lies in the real subspace
\[
 W_j=\Span_{\R}\{e_j,\one,\tau e_j\},
\]
since
\[
 v_j=(\operatorname{Im}D_{jj})e_j+(\operatorname{Im}\lambda)\one,\qquad
 \ii v_j=\tau e_j-(\operatorname{Re}D_{jj})e_j-(\operatorname{Re}\lambda)\one .
\]
Thus $T_j=q_\tau(W_j)$ is a compact real subtorus of dimension at most three containing $q_\tau(\C v_j)$, since $W_j$ is spanned by lattice vectors. These lattices have precisely the kind of incidence excluded by \eqref{eq:dioph}. We can nevertheless choose the second moduli point independently of the first.

\begin{lemma}\label{lem:periods}
The image $p(\mathcal L)$ is Zariski dense in $\Ag_{n,\C}$. There exists $\tau\in\mathcal L$ such that $b=p(\tau)\in M(\C)$ and $(a,b)$ is generic over $k$ in $M\times M$.
\end{lemma}
\begin{proof}
Let $E\subseteq\HH_n$ be the inverse image of the Zariski closure of $p(\mathcal L)$. It is closed analytic, invariant under $\Sp(2n,\Z)$ and contains $\mathcal L$. For $\nu\in\Z^n$ set
\[
 R_\nu=\operatorname{diag}(\nu),\qquad D_\nu=(R_\nu-\ii I)^{-1},\qquad u=(R_\nu-\ii I)\one=\nu-\ii\one .
\]
Each diagonal entry of $D_\nu$ has positive imaginary part. The integral symplectic matrix $\left(\begin{smallmatrix}R_\nu&-I\\ I&0\end{smallmatrix}\right)$ acts by $Z\mapsto R_\nu-Z^{-1}$. For small complex $\lambda$, the rank-one inverse formula gives
\[
R_\nu-(D_\nu+\lambda\one\one^T)^{-1}=\ii I+\frac{\lambda}{1+\lambda\one^T u}\,uu^T\in E .
\]
The scalar multiplier of $uu^T$ has derivative $1$ at $\lambda=0$. Hence $E$ contains the germ at $\ii I$ of the line in direction $uu^T$ for every $u\in\Z^n-\ii\one$.

Expand a local defining function of $E$ at $\ii I$ as $\sum_m P_m(Z-\ii I)$ with $P_m$ homogeneous. Each polynomial $P_m(uu^T)$ vanishes on the translated integer grid, hence on $\C^n$ by successive univariate interpolation. Applying this to every defining function gives the line germs for all $u$.

For $0\ne u\in\R^n$ the inverse image of $E$ under $s\mapsto\ii I+suu^T$ is analytic in the half-plane $\operatorname{Im}s>-1/\|u\|^2$. It contains a neighborhood of zero and hence the entire real axis.

Choose $u\in\R^n$ with algebraically independent entries over $\Q$. The products $u_i u_j$ for $i\le j$ are linearly independent over $\Q$, so the line $suu^T$, $s\in\R$, is dense modulo $\Sym_n(\Z)$ in $\Sym_n(\R)$. Indeed every nonconstant character has nonzero frequency on the line, hence limiting mean zero. Trigonometric approximation gives equidistribution. Since $E$ is closed and invariant under integral symmetric translations, it contains the maximally totally real slice $\ii I+\Sym_n(\R)$. The identity theorem gives $E=\HH_n$.

Since $\mathcal L$ is connected and $|k(a)|<\cont$, the argument following \cref{lem:analytic-avoidance} gives $b=p(\tau)$ generic over $k(a)$ in $M$. The point $a$ is generic over $k$, so the pair has transcendence degree $2\dim M$ over $k$, as required.
\end{proof}

The small dimension of the subtori $T_j$ lets us translate them together to avoid any closed algebraic subset of codimension at least two.

\begin{lemma}\label{lem:positive-avoidance}
For every $\tau\in\mathcal L$ and every closed algebraic subset $Z\subset B_\tau$ of codimension at least two, $B_\tau\setminus Z$ is dominable. Every smooth projective variety birational to $B_\tau$ is dominable.
\end{lemma}
\begin{proof}
Write $B=B_\tau$. If $Z=\varnothing$, use the universal cover. Otherwise each $Z-T_j$ is compact and has measure zero. Indeed, on each smooth stratum of $Z$ the domain of the subtraction map $Z\times T_j\to B$ has real dimension at most $(2n-4)+3=2n-1$. Choose $b_0$ outside the finite union of these sets. Then
\[
 \delta=\dist\Bigl(Z,\bigcup_{j=1}^n(b_0+T_j)\Bigr)>0.
\]
Apply \cref{lem:combine} to $v_1,\ldots,v_n$ with $\eps<\delta$. Since $q_\tau$ is distance nonincreasing and $q_\tau(\C v_j)\subset T_j$, the map $b_0+q_\tau\circ G_n$ takes values in $B\setminus Z$ and has full rank at the origin.

For a smooth projective model $Y$ of $B$, project the closed graph of $B\dashrightarrow Y$ to $B$. This proper birational map to a smooth variety is an isomorphism over an open set $U$ with complement of codimension at least two \cite[Tag 0BFP]{Stacks}. The induced map $U\to Y$ is an isomorphism on a dense open set. The image of the full-rank locus of a dominating map $\C^n\to U$ contains a Euclidean open set, so it meets this locus. The composite dominates $Y$.
\end{proof}

\subsection{Change of embedding and proof of \texorpdfstring{\cref{thm:conjugate}}{Theorem \getrefnumber{thm:conjugate}}}\label{sec:transport}

We use joint genericity to place the two moduli points on one curve and prescribe the action of $\sigma$ on a rational function field.

\begin{lemma}\label{lem:translation}
Let $k\subset\C$ be algebraically closed, let $T$ be an integral affine $k$-variety of dimension $d\ge1$, and suppose $(x,y)\in T(\C)^2$ is generic over $k$ in $T\times_k T$. There are an algebraically closed field $k\subseteq K\subset\C$, an element $t\in K(x)$ transcendental over $K$ and $\sigma\in\Aut(\C/K)$ such that
\[
 \C=\overline{K(t)},\qquad \sigma(t)=t+1,\qquad \sigma(x)=y.
\]
\end{lemma}
\begin{proof}
Choose a finite surjective morphism $f\colon T\to\Aff^d_k$ by Noether normalization \cite[Tag 00OY]{Stacks}. Put $u=f(x)$ and $v=f(y)$. The $2d$ coordinates of $(u,v)$ are algebraically independent over $k$. Set
\[
 \delta=v_1-u_1,\qquad t=u_1/\delta,\qquad m_i=\frac{v_i-u_i}{\delta},\qquad h_i=u_i-m_i u_1\quad(2\le i\le d).
\]
The new parameters are also algebraically independent. Indeed, $u_1=\delta t$ and $v_1=\delta(t+1)$, and the other coordinates are recovered from the equations of the line
\[
 \ell\colon\quad w_i=m_iw_1+h_i\qquad(2\le i\le d).
\]
Let $L=k(m,h)$ and $C_0=f_L^{-1}(\ell)$. We claim that $C_0$ is a geometrically integral curve over $L$. For $d=1$ this holds with $L=k$ and $C_0=T$.

For $d\ge2$ let $D=\Aff_k^{2d-2}$ parametrize the slopes and intercepts. The incidence scheme
\[
 I=\{(p,m,h)\in T\times_k D:\ f_i(p)=m_i f_1(p)+h_i,\ 2\le i\le d\}
\]
is isomorphic to $T\times_k\Aff_k^{d-1}$ by eliminating $h$. The map $I\to D\times_k\Aff^1_k$ given by $(m,h,s)$ with $s=f_1(p)$ is finite surjective by base change from $f$. Thus the generic fiber of $I\to D$ is the integral curve $C_0$, identifying $k(D)$ with $L$.

On the open set $s\ne s'$ in $I\times_D I$, the two projected points determine the line uniquely. Forgetting $(m,h)$ therefore identifies this open set with $f_1(p)\ne f_1(p')$ in $T\times_k T$. It is integral and dominates $D$, since every line admits lifts of two points with distinct first coordinates. Its generic fiber
\[
                 (C_0\times_L C_0)_{s\ne s'}
\]
is therefore integral. Every geometric component $C_i$ of $C_0$ dominates $C_0$ \cite[Tag 04KX]{Stacks}, has dimension one and maps finitely onto the line. Hence every product $C_i\times_{\overline L} C_j$ meets $s\ne s'$. These products are irreducible over $\overline L$, and their restrictions are precisely the geometric components of the open set.

If there were several $C_i$, the pairs with $i=j$ and those with $i\ne j$ would form two nonempty Galois-stable classes. This contradicts transitivity on the geometric components of an integral variety \cite[Tag 04KY]{Stacks}. Characteristic zero gives geometric reducedness as well.

Extend $\{t\}$ to a transcendence basis $\{t\}\cup E$ of $\C$ over $L(\delta)$ and let $K$ be the algebraic closure of $L(\delta,E)$ in $\C$. Then $t$ is transcendental over $K$ and $\C=\overline{K(t)}$. Both $x$ and $y$ lie on the integral curve $C=(C_0)_K$. They are generic over $K$ since $s$ takes the transcendental values $\delta t$ and
$\delta(t+1)$ there. Evaluation embeds $K(C)$ into $\C$ with images $K(x)$ and $K(y)$, respectively. The induced $K$-isomorphism $K(x)\to K(y)$ takes $x$ to $y$ and, by evaluating $s/\delta$, takes $t$ to $t+1$. Both fields have algebraic closure $\C$. Extending the isomorphism to their algebraic closures gives $\sigma$ as claimed
\cite[Tags 030F and 09GV]{Stacks}.
\end{proof}

\Needspace{6\baselineskip}
\begin{proof}[Proof of \cref{thm:conjugate}]
For the given $S$, take $A$, $\pi\colon X\to A$ and $B=B_\tau$ as in \cref{sec:periods,lem:periods}. By \cref{thm:periodfamily}, $X$ is special with $\kappa(X)=0$ and satisfies \eqref{eq:ball}. The rank assertion follows from \eqref{eq:cylinder} with $p=n$. In particular $X$ is not dominable. Apply \cref{lem:translation} to $T=M_k$ and the pair $(a,b)=([A],[B])$. We obtain $K\supset k$, $t\in K(a)$ and $\sigma\in\Aut(\C/K)$ with $\C=\overline{K(t)}$, $\sigma(t)=t+1$ and $\sigma(a)=b$.

The moduli map is defined over $\Q$, so $[A^\sigma]=\sigma(a)=[B]$. As geometric points classify principally polarized abelian varieties up to isomorphism, we may identify $A^\sigma$ with $B$. This uses only the moduli points. Base change gives
\[
 X^\sigma\setminus(\pi^\sigma)^{-1}(Z_-^\sigma) \ \xrightarrow{\ \sim\ }\ B\setminus Z_-^\sigma .
\]
Since $Z_-^\sigma$ has codimension two, \cref{lem:positive-avoidance} gives a dominating map into the right side and hence into the isomorphism locus of $X^\sigma$. Every smooth projective model of $B$ is dominable by the same lemma, so $X$ and $X^\sigma$ cannot be birational over $\C$.

It remains to choose a single model for all $S$. The morphism $\pi$, its rational inverse, the polarization and a projective embedding of $X$ descend to a finitely generated extension $F/\Q$ \cite[Tag 01ZM]{Stacks}. We may check smoothness and geometric connectedness over $\C$. For the resulting embedding $\iota$ we have $a\in M(\iota(F))$, so $t\in K(a)\subseteq K(\iota(F))$.

There are only countably many models up to isomorphism. Indeed, each $F$ is the fraction field of a finitely presented $\Q$-domain and is itself countable.

Suppose each model $j$ fails for some $S_j$ of cardinality less than $\cont$. Then $S_*=\bigcup_jS_j$ also has cardinality less than $\cont$. Otherwise identify $S_*$ with the set of binary sequences and partition the coordinates into countably many infinite blocks. On block $j$ choose a sequence missed by the restrictions of $S_j$. Combining the blocks gives a sequence outside every $S_j$, a contradiction.

The construction for $S_*$ descends to some model $j$. The same $K,t,\iota,\sigma$ then work for $S_j\subseteq S_*$, a contradiction.

\end{proof}

Since $\C$ is algebraic over $K(t)$, we have $|K|=\cont$. The embedding $\iota$ must be allowed to vary. Otherwise taking $S=\iota(F)$ would force $\sigma$ to fix the realization.

The finitely generated extension $K(\iota(F))/K$ is algebraic, hence finite, over $K(t)$. It is the function field of a geometrically integral $K$-curve, the normalization of $\Aff^1_K$ in this extension. Inclusion into $\C$ and restriction of $\sigma$ give the two embeddings after composition with $\iota$. Translation on $K(t)$ need not induce an automorphism of the curve.

The projection $X^\sigma\to X$ is a $K$-isomorphism by base change and is semilinear over $\C$. Consequently, any tuple of generators of $F/\Q$ satisfies the same polynomial relations over $K$ under $\iota$ and $\sigma\circ\iota$, although the corresponding varieties differ in dominability.

\smallhead{The two birational classes}
Every holomorphic map $\C^n\to A$ of full rank somewhere meets some center of $Z_-$ transversely. Otherwise dilation about a regular point and lifting to the universal cover would give admissible balls with arbitrarily large Jacobian, contradicting \cref{prop:jac}. Thus $A\setminus Z_-$ is not dominable. On $B=A^\sigma$ a dominating map can avoid any prescribed closed algebraic subset of codimension at least two (\cref{lem:positive-avoidance}).

The period lattices also distinguish $A$ and $B$. For any complex line $\ell$ in the universal cover of $A$, the Lie algebra of $\overline{q(\ell)}$ contains $\ell$ and is spanned over $\R$ by lattice vectors. Its real dimension is at least seven by
\eqref{eq:dioph}. On $B$ the projected lines $\C v_j$ of \cref{sec:periods} have closures of real dimension at most three. An isogeny identifies the spaces of lines via its differential and preserves these dimensions by compactness and finiteness of the kernel. Hence $A$ and $B$ are not isogenous over $\C$.

\section*{Acknowledgments}
We used OpenAI's ChatGPT to help draft and revise the manuscript and to develop and
check the proofs. We take full responsibility for the contents of this paper.

\Needspace{11\baselineskip}

\end{document}